\documentclass[11pt,twoside]{amsart}
\usepackage{amsmath,amssymb,amsthm,mathtools,enumitem}
\usepackage{xcolor}
\usepackage[noadjust]{cite}
\usepackage{indentfirst}
\usepackage{microtype}
\allowdisplaybreaks[4]
\newcommand{\rev}[1]{\textcolor{.}{#1}}
\numberwithin{equation}{section}
\newtheorem{theorem}{Theorem}[section]
\newtheorem{proposition}[theorem]{Proposition}
\newtheorem{lemma}[theorem]{Lemma}
\newtheorem{corollary}[theorem]{Corollary}
\theoremstyle{remark}
\newtheorem{remark}[theorem]{Remark}
\newcommand{\R}{\mathbb R}
\newcommand{\dx}{\,dx}
\newcommand{\norm}[1]{\lVert#1\rVert}
\DeclareMathOperator{\diver}{div}
\newcommand{\E}{\mathcal E}
\title[Sharp logarithmic inequalities for Lipschitz functions]{Sharp logarithmic inequalities for Lipschitz functions and quadratic stability}
\author[B. Li]{Baihong Li}
\address{B. Li, School of Mathematics, Jilin University, Changchun 130012, PR China}
\email{\href{mailto:bhlimath@zohomail.com}{bhlimath@zohomail.com}}
\author[J. Mederski]{Jaros\l aw Mederski}
\address{J. Mederski, Institute of Mathematics, Polish Academy of Sciences, ul. \'Sniadeckich 8, 00-656 Warsaw, Poland;
	\newline\indent and Faculty of Mathematics and Computer Science, Nicolaus Copernicus University, ul. Chopina 12/18, 87-100 Toru\'n, Poland}
\email{\href{mailto:jmederski@impan.pl}{jmederski@impan.pl}}
\author[X. Zeng]{Xiangjian Zeng}
\address{X. Zeng, Institute of Mathematics, Polish Academy of Sciences, ul. \'Sniadeckich 8, 00-656 Warsaw, Poland;
	\newline\indent and Faculty of Mathematics, Informatics and Mechanics, University of Warsaw, ul. Banacha 2, 02-097 Warsaw, Poland}
\email{\href{mailto:xzeng@impan.pl}{xzeng@impan.pl}}
\date{}

\usepackage[colorlinks=true,hypertexnames=false,
linkcolor=blue,anchorcolor=black,citecolor=blue,urlcolor=black,
linktocpage,pdfpagelabels,bookmarksnumbered,bookmarksopen]{hyperref}
\usepackage[hyperpageref]{backref}
\hypersetup{pdfauthor={Baihong Li, Jarosław Mederski and Xiangjian Zeng},
	pdftitle={Sharp logarithmic inequalities for Lipschitz functions and quadratic stability},
	pdfsubject={Sharp logarithmic inequalities and quadratic stability},
	pdfkeywords={Logarithmic inequality, Lipschitz functions, endpoint Gagliardo\textendash Nirenberg inequality, Schwarz rearrangement,
		conical optimizer, stability}}

\begin{document}
	
	\begin{abstract}
		We prove a sharp logarithmic inequality which bounds the entropy
		$\int_{\mathbb R^N}|u|^2\log|u|^2\,dx$ of a globally Lipschitz function $u$
		of unit $L^2$ norm in terms of its Lipschitz constant, in every dimension
		$N\ge1$. We compute the
		optimal constant and characterize all optimizers as cones up to
		translation, sign, and mass-preserving dilation. Moreover, we classify all optimizers of the classical endpoint Gagliardo--Nirenberg inequality as cones.
		The logarithmic
		deficit controls the squared $L^2$ distance to the full family of
		conical optimizers, and the exponent $2$ is optimal. 
	\end{abstract}
	
	\maketitle
	
	\section{Introduction and main results}\label{sec:intro}
	
	Let $N\ge1$. We seek the smallest constant $C_N\in\R$ such that
	every globally Lipschitz function $u\colon\R^N\to\R$ satisfying
	\begin{equation}\label{eq:unit-mass}
		\int_{\R^N}|u|^2\,dx=1
	\end{equation}
	obeys
	\begin{equation}\label{eq:problem}
		\int_{\R^N}|u|^2\log|u|^2\,dx
		\le\frac{2N}{N+2}\log\|\nabla u\|_{L^\infty(\R^N)}+C_N.
	\end{equation}
	We use the Euclidean length when taking the $L^\infty$ norm of the gradient,
	the natural logarithm, and the convention $0\log0=0$.
	\par
	{\color{black} In this paper we ask how large the entropy $\int_{\R^N}\rho\log\rho\,dx$
		of a probability density $\rho=|u|^2$ can be under a fixed bound on the slope of $\sqrt{\rho}$.
		Can we classify all densities that attain this maximum?
		If the entropy falls short of the maximum by at most $\varepsilon$, how close in $L^2$
		must $\sqrt{\rho}$ be to the square root of a maximizing density? Can we bound this distance by a constant
		times $\varepsilon^{1/2}$, and is the exponent $1/2$ optimal?}
	\par
	The positive part of the integrand in \eqref{eq:problem} is integrable (see
	Lemma~\ref{lem:height}), while the
	integral of its negative part may be infinite, in which case
	\eqref{eq:problem} holds trivially. Since no constant function
	satisfies \eqref{eq:unit-mass}, the gradient norm in
	\eqref{eq:problem} is positive.
	We write $\|f\|_r$ for the norm in $L^r(\R^N)$, $1\le r\le\infty$.
	\par
	The existence of a finite admissible constant follows from the
	classical endpoint Gagliardo--Nirenberg inequality (see
	\cite{Nirenberg1959} for the general interpolation theorem)
	\begin{equation}\label{eq:GN}
		\|u\|_\infty
		\le H_N
		\|\nabla u\|_\infty^{N/(N+2)}\|u\|_2^{2/(N+2)},
		\qquad
		H_N:=
		\left(\frac{(N+1)(N+2)}{2|B_1|}\right)^{1/(N+2)}>1,
	\end{equation}
	where $B_1$ is the Euclidean unit ball and
	$|B_1|=\pi^{N/2}/\Gamma(N/2+1)$.
	Integrating Talenti's rearrangement estimate
	\cite[Theorem~3.A, (3.1.b)--(3.1.c)]{Talenti1994} gives \eqref{eq:GN}
	with the sharp constant $H_N$\rev{, and equality holds for cones.
		If the gradient is measured in $L^p(\R^N)$ with $N<p<\infty$, the best
		constant in the corresponding inequality was obtained by Liu and
		Wang~\cite{LiuWang2024} (see also the references therein).} In Proposition~\ref{prop:GN-optimizers}
	we characterize all optimizers \rev{of \eqref{eq:GN}} by a direct comparison with cones.
	\rev{To the best of our knowledge, this characterization is new.}
	Moreover, we observe that	
	$H_N>1$, that is,
	$2|B_1|<(N+1)(N+2)$, because $|B_1|=2$ if $N=1$ and
	$|B_1|\le8\pi^2/15<6$ in every dimension.
	Lemma~\ref{lem:height} gives a direct proof of \eqref{eq:GN}.
	Taking \eqref{eq:unit-mass} into account, we deduce from \eqref{eq:GN} that
	\begin{align*}
		\int_{\R^N}|u|^2\log|u|^2\,dx
		&\le\log\|u\|_\infty^2
		\le\frac{2N}{N+2}\log\|\nabla u\|_\infty
		+2\log H_N.
	\end{align*}
	Consequently, the optimal constant satisfies
	\begin{equation}\label{eq:GN-upper}
		C_N\le2\log H_N
		=\frac{2}{N+2}\log\frac{(N+1)(N+2)}{2|B_1|}.
	\end{equation}
	
	It is natural to ask whether the optimal Gagliardo--Nirenberg constant
	also gives the optimal constant in \eqref{eq:problem}, that is, whether
	equality holds in \eqref{eq:GN-upper}. The answer is \emph{negative}. We prove
	that
	\begin{equation*} C_N=2\log H_N-
		2\sum_{j=3}^{N+2}\frac1j.
	\end{equation*}
	In particular, although $\log H_N>0$, the optimal constant is negative
	in every dimension (see Theorem~\ref{thm:logarithmic} below). For
	example, in dimension one,
	\[
	C_1=\frac23\left(\log\frac32-1\right)<0.
	\]
	This is why we seek $C_N$ not only among
	positive constants, although every sufficiently large positive constant is
	admissible in \eqref{eq:problem}.
	
	For a globally Lipschitz function $u\in L^2(\R^N)$, we define the \emph{entropy} by
	\[
	\E(u)=\int_{\R^N}|u|^2\log|u|^2\,dx.
	\]
	By Lemma~\ref{lem:height}, we have $\E(u)\in[-\infty,\infty)$. We follow the sign
	convention used in logarithmic Sobolev inequalities
	(see, e.g., \cite{DelPinoDolbeault2003} and references therein).
	The coefficient $2N/(N+2)$
	of the logarithm of the gradient norm in \eqref{eq:problem} is
	determined by scaling. Indeed, let $u$ be globally Lipschitz with
	$\|u\|_2=1$. For $t>0$, the function $u_t(x)=t^{N/2}u(tx)$ satisfies
	$\|u_t\|_2=1$ and
	\begin{equation}\label{eq:scaling}
		\E(u_t)=\E(u)+N\log t,
		\qquad
		\|\nabla u_t\|_\infty=t^{(N+2)/2}\|\nabla u\|_\infty.
	\end{equation}
	If $\E(u)>-\infty$ and \eqref{eq:problem} held with $2N/(N+2)$ replaced by some $b\in\R$,
	then, applying it to $u_t$, we would deduce that
	$[N-b(N+2)/2]\log t$ is bounded above for $t>0$.
	Letting $t\to0^+$ and $t\to\infty$, we get $b=2N/(N+2)$.
	\par
	We always use the continuous representative of a globally Lipschitz
	function $u$ and understand its gradient in the weak sense. Then
	$\|\nabla u\|_\infty$ is the smallest Lipschitz constant of $u$. In
	particular,
	\begin{equation*}
		|u(x)-u(y)|\le\|\nabla u\|_\infty|x-y|
		\qquad\text{for all }x,y\in\R^N.
	\end{equation*}
	We say that $u$ is globally $L$-Lipschitz if
	$\|\nabla u\|_\infty\le L$.
	With $H_N$ as in \eqref{eq:GN} and $t_+=\max\{t,0\}$, we define the \emph{cone}
	\begin{equation*}
		Z(x)=(H_N-|x|)_+\qquad(x\in\R^N),
	\end{equation*}
	\enlargethispage{\baselineskip}%
	which satisfies $\|Z\|_2=1$ by \eqref{eq:cone-mass} below.
	The density $Z^2$ also maximizes the R\'enyi entropy of order $3/2$
	among probability densities with the same first absolute moment
	\cite[Lemma~3.1]{LutwakYangZhang2004}.
	\par
	Our first main result is the sharp logarithmic inequality under the
	normalization \eqref{eq:unit-mass}.
	\par
	\begin{theorem}\label{thm:logarithmic}
		Let $N\ge1$ and let $u\colon\R^N\to\R$ be globally Lipschitz
		with $\int_{\R^N}|u|^2\,dx=1$. Then
		\begin{equation}\label{eq:sharp}
			\int_{\R^N}|u|^2\log|u|^2\,dx\le\frac{2N}{N+2}\log\|\nabla u\|_{L^\infty(\R^N)}+C_N,
		\end{equation}
		where
		\[
		C_N=2\log H_N-2\sum_{j=3}^{N+2}\frac1j
		<-\frac{N}{N+2}<0.
		\]
		The constant $C_N$ is optimal. Equality holds if and only if,
		for some $x_0\in\R^N$ and $\sigma\in\{-1,1\}$,
		\begin{equation}\label{eq:extremals}
			u(x)=\sigma\lambda^{N/2}Z\bigl(\lambda(x-x_0)\bigr),
			\qquad \lambda=\|\nabla u\|_\infty^{2/(N+2)}.
		\end{equation}
	\end{theorem}
	\par
	{\color{black} Under the unit-mass condition, \eqref{eq:sharp} and \eqref{eq:GN}
		have exactly the same optimizers, namely the cones in \eqref{eq:extremals}.}
	The deficit in the inequality \eqref{eq:sharp} also controls the
	distance to the set of optimizers.
	For a globally Lipschitz function $u$ with $\|u\|_2=1$ and
	$\E(u)>-\infty$, we define the \emph{deficit}
	\begin{equation}\label{eq:deficit}
		\delta(u):=C_N+\frac{2N}{N+2}\log\|\nabla u\|_\infty-\E(u).
	\end{equation}
	By Theorem~\ref{thm:logarithmic}, $\delta(u)\ge0$, and $\delta(u)=0$ if
	and only if $u$ is of the form \eqref{eq:extremals}. The deficit is
	invariant under translations, a change of sign, and the mass-preserving
	dilations $u\mapsto t^{N/2}u(t\,\cdot)$, $t>0$. The set of all
	optimizers of unit mass is
	\begin{equation*} \mathcal M=
		\left\{\sigma\lambda^{N/2}Z\bigl(\lambda(\cdot-y)\bigr):
		\sigma\in\{-1,1\},\ \lambda>0,\ y\in\R^N\right\}.
	\end{equation*}
	The stability problem for \eqref{eq:sharp} is the analogue of the
	question raised by Brezis and
	Lieb~\cite[p.~75, question~(c)]{BrezisLieb1985} for the classical
	Sobolev inequality: does the deficit control a natural distance to the
	family of optimizers? Their question was answered by Bianchi and
	Egnell~\cite{BianchiEgnell1991}, who obtained a quadratic remainder
	term. We obtain the same exponent for the logarithmic deficit
	\eqref{eq:deficit} under the Lipschitz constraint.
	\par
	\begin{theorem}
		\label{thm:stability}
		For every $N\ge1$ there is a constant $c_N>0$ such that every
		globally Lipschitz function $u\colon\R^N\to\R$ with
		$\int_{\R^N}|u|^2\,dx=1$ and a finite entropy satisfies
		\begin{equation}\label{eq:stability-manifold}
			\delta(u)\ge c_N\inf_{w\in\mathcal M}\|u-w\|_2^2.
		\end{equation}
		The exponent $2$ cannot be replaced by any smaller positive
		exponent.
	\end{theorem}
	\par
	The infimum in \eqref{eq:stability-manifold} is taken over all
	translations, mass-preserving dilations, and signs, and both sides of
	\eqref{eq:stability-manifold} are invariant under these symmetries.
	{\color{black} Remark~\ref{rem:prescribed-slope} below answers the opening questions for a prescribed
		slope bound, which fixes the scale of the maximizing cone.}
	In addition, Proposition~\ref{prop:centered-stability} below compares
	$u$ after normalization with the optimizer centered at a maximum point
	of $|u|$. It gives uniform convergence and the optimal rate for the height deficit.
	\par
	The \emph{logarithmic Sobolev inequality} of Gross~\cite{Gross1975}
	states that, for the standard Gaussian probability measure
	$d\gamma_N(x)=(2\pi)^{-N/2}e^{-|x|^2/2}\dx$,
	\begin{equation*} \int_{\R^N}u^2\log u^2\,d\gamma_N
		\le2\int_{\R^N}|\nabla u|^2\,d\gamma_N,
		\qquad \int_{\R^N}u^2\,d\gamma_N=1,
	\end{equation*}
	for $u\in W^{1,2}(\R^N,d\gamma_N)$. Its sharp Euclidean form, which is
	associated with the heat semigroup and was studied by
	Weissler~\cite{Weissler1978}, reads
	\begin{equation*} \int_{\R^N}|u|^2\log|u|^2\dx
		\le\frac N2\log\!\left(
		\frac{2}{\pi eN}\int_{\R^N}|\nabla u|^2\dx\right),
		\qquad u\in W^{1,2}(\R^N),\quad\|u\|_2=1,
	\end{equation*}
	and its optimizers are the normalized isotropic Gaussian functions, up
	to sign, translation, and mass-preserving dilation.
	Carlen~\cite{Carlen1991} characterized the equality cases and
	proved a strengthened inequality with a remainder term. An
	information-theoretic precursor is the Fisher--Shannon inequality of
	Stam~\cite{Stam1959}.
	\par
	Del Pino and Dolbeault~\cite{DelPinoDolbeault2003} proved the sharp
	Euclidean $L^p$ logarithmic Sobolev inequality for $1<p<N$, with
	$\|u\|_p=1$ and the gradient measured in $L^p(\R^N)$.
	For related sharp Gagliardo--Nirenberg inequalities, see Bolley et al.~\cite{BolleyEtAl2020}.
	Here we keep the $L^2$ normalization and measure the gradient in $L^\infty(\R^N)$.
	The assumptions of Theorem~\ref{thm:logarithmic} do not imply
	$u\in W^{1,2}(\R^N)$ (see Remark~\ref{rem:admissible-class}), so the
	classical Euclidean logarithmic Sobolev
	inequality does not apply directly to the full admissible class.
	\par
	A sharp logarithmic inequality with a Lipschitz
	constant was obtained by Fujita~\cite{Fujita2011}. It bounds
	the entropy of a probability density $\rho=e^f$ on $\R^N$ in
	terms of the Lipschitz constant of $f=\log\rho$. In
	\eqref{eq:problem} the density is $\rho=|u|^2$, and the
	constraint bounds the slope of $\sqrt\rho=|u|$. In dimension
	$N=1$, Fujita's inequality yields \eqref{eq:problem} with the sharp
	constant $C_1$ (see Remark~\ref{rem:one-dimensional}).
	Our rearrangement proof works in every dimension and is the basis for the stability
	analysis in Section~\ref{sec:stability}.
	\par
	Stability estimates for logarithmic Sobolev inequalities were
	obtained in the Gaussian setting by Fathi, Indrei, and
	Ledoux~\cite{FathiIndreiLedoux2016} and by Eldan, Lehec, and
	Shenfeld~\cite{EldanLehecShenfeld2020}. Dolbeault, Esteban,
	Figalli, Frank, and Loss~\cite[Corollaries~1.2 and~4.4]{DEFFL2025}
	proved stability estimates with dimension-free constants and quadratic
	remainders in $L^2(\R^N,d\gamma_N)$ and in $L^2(\R^N)$, in the Gaussian
	and Euclidean settings, respectively.
	\par
	{\color{black} \rev{Following the strategy of Bianchi and Egnell~\cite{BianchiEgnell1991}
			for the Sobolev inequality, we prove Theorem~\ref{thm:stability} by
			combining a compactness result with a quadratic estimate near the
			optimizers. The compactness follows from a sharp upper bound for the
			entropy at fixed height (Lemma~\ref{lem:entropy-height-bound}).
			For the quadratic estimate we normalize $\|\nabla u\|_\infty=1$ and
			argue by contradiction. A radial calibration
			(Lemma~\ref{lem:logarithmic-calibration}) forces the limit of the
			normalized perturbations of $Z$ to depend only on $x/|x|$, and the
			spectral gap on the sphere then yields a contradiction for $N\ge2$.}}
	The constant $c_N$ is not explicit.
	\par
	The paper is organized as follows. In Section~\ref{sec:comparison} we
	prove the rearrangement and comparison lemmas \rev{and characterize the
		optimizers of \eqref{eq:GN}}. In
	Section~\ref{sec:sharp-proof} we prove Theorem~\ref{thm:logarithmic}.
	Section~\ref{sec:stability} is devoted to the sharp bound at fixed height,
	the recovery estimates and quadratic stability.
	\par
	\section{Geometry and one-crossing comparison}\label{sec:comparison}
	
	Throughout the paper, all functions are real-valued. We write
	$B_r(x)=\{y\in\R^N:|y-x|<r\}$ and $B_r=B_r(0)$.
	Moreover, $|E|$ denotes the Lebesgue measure of a measurable set
	$E\subset\R^N$, and $e_1,\ldots,e_N$ denote the standard basis vectors of $\R^N$.
	
	In this section we establish the rearrangement and comparison results
	used throughout the paper. We begin with the integrals of cones.
	For $a>0$, write $z_a(x)=(a-|x|)_+$, so that $Z=z_{H_N}$.
	For $s\ge1$, polar coordinates and the beta integral give
	\[
	\int_{\R^N}z_a^s\dx=\frac{|B_1|N!\,a^{N+s}}{\prod_{j=1}^N(s+j)},
	\]
	and $z_a^s|\log z_a|$ is bounded on $B_a$ uniformly for $s$ in bounded subsets of $[1,\infty)$.
	Taking $s=2$ and using the definition of $H_N$ in \eqref{eq:GN}, we get
	\begin{equation}\label{eq:cone-mass}
		\int_{\R^N}z_a^2\dx=\left(\frac{a}{H_N}\right)^{N+2}.
	\end{equation}
	Differentiating the formula for $\int_{\R^N}z_a^s\dx$ with respect to $s$ at $s=2$
	and using the formula for $C_N$ in Theorem~\ref{thm:logarithmic}, we get
	\begin{equation}\label{eq:cone-log}
		\E(z_a)=\left(\frac{a}{H_N}\right)^{N+2}
		\left(C_N+2\log\frac{a}{H_N}\right).
	\end{equation}
	\begin{lemma}\label{lem:height}
		Let $u\not\equiv0$ be a globally Lipschitz function in
		$L^2(\R^N)$. Then $\norm{\nabla u}_\infty>0$, $u$ is bounded,
		$u(x)\to0$ as $|x|\to\infty$, and $|u|$ attains its maximum. Moreover,
		\begin{equation}\label{eq:peak-bound}
			\int_{\R^N}|u|^2\dx\ge
			\norm{\nabla u}_\infty^{-N}\left(\frac{\norm{u}_\infty}{H_N}\right)^{N+2}.
		\end{equation}
		In addition,
		\[
		\int_{\R^N}\bigl(|u|^2\log|u|^2\bigr)_+\dx
		<\infty.
		\]
	\end{lemma}
	\par
	\begin{proof}
		Since a nonzero constant does not belong to $L^2(\R^N)$, we have
		$\norm{\nabla u}_\infty>0$. Let $x_0\in\R^N$. The Lipschitz bound gives
		\[
		|u(x)|\ge\bigl(|u(x_0)|-\norm{\nabla u}_\infty|x-x_0|\bigr)_+.
		\]
		Hence, by \eqref{eq:cone-mass} with $a=|u(x_0)|/\norm{\nabla u}_\infty$,
		\[
		\begin{aligned}
			\int_{\R^N}|u|^2\dx
			&\ge\int_{\R^N}\bigl(|u(x_0)|-\norm{\nabla u}_\infty|x-x_0|\bigr)_+^2\dx\\
			&=\norm{\nabla u}_\infty^{-N}\left(\frac{|u(x_0)|}{H_N}\right)^{N+2}.
		\end{aligned}
		\]
		Taking the supremum over $x_0$ gives \eqref{eq:peak-bound} and shows that $u$ is bounded.
		\par
		Next, suppose that $u(x)$ does not tend to $0$ as $|x|\to\infty$. Then
		there are $\eta>0$ and points $x_k\in\R^N$, $k\ge1$, such that
		$|u(x_k)|\ge2\eta$ and $|x_k-x_l|\ge2\eta/\norm{\nabla u}_\infty$ for
		$k\ne l$. By the Lipschitz bound, $|u|\ge\eta$ on each of the pairwise
		disjoint balls $B_{\eta/\norm{\nabla u}_\infty}(x_k)$, which
		contradicts $u\in L^2(\R^N)$. Hence $u(x)\to0$ as $|x|\to\infty$.
		Since $u$ is continuous and $u\not\equiv0$, it follows that $|u|$
		attains its maximum.
		\par
		Finally,
		\[
		\bigl(|u|^2\log|u|^2\bigr)_+
		\le 2\bigl(\log\norm{u}_\infty\bigr)_+|u|^2,
		\]
		and the right-hand side is integrable.
	\end{proof}
	\par
	For a nonnegative measurable function $v$ on $\R^N$ whose positive
	superlevel sets have finite measure, we denote by $v^*$ its \emph{Schwarz
		symmetric decreasing rearrangement}, that is,
	\begin{equation}\label{eq:rearrangement-definition}
		v^*(x)=\sup\bigl\{t>0:|\{y\in\R^N:v(y)>t\}|>|B_1||x|^N\bigr\}
		\qquad(x\in\R^N),
	\end{equation}
	with the convention $\sup\emptyset=0$. The function $v^*$ is radial and
	nonincreasing in $|x|$, and its positive superlevel sets have the same
	measures as those of $v$:
	\[
	|\{x\in\R^N:v^*(x)>t\}|=|\{x\in\R^N:v(x)>t\}|
	\qquad\text{for every }t>0.
	\]
	Indeed, the function $t\mapsto|\{v>t\}|$ is nonincreasing and
	right-continuous, so that, by \eqref{eq:rearrangement-definition}, the
	set $\{v^*>t\}$ is the open ball centered at the origin whose measure
	is $|\{v>t\}|$.
	We identify a radial function $f$ on $\R^N$ with its profile and write
	$f(r)$ for its value on the sphere $\{|x|=r\}$, $r\ge0$.
	It is known that the Schwarz rearrangement does not increase the
	Lipschitz constant (see Talenti~\cite[Theorem~1.C and p.~190]{Talenti1994}).
	For the
	reader's convenience, we include a short proof based on the
	Brunn--Minkowski inequality \cite{G} (cf.~\cite[Example~4.3(ii) and Theorem~4.11]{BianchiEtAl2024}).
	\par
	\begin{lemma}\label{lem:rearrangement}
		Let $u\in L^2(\R^N)$ be globally Lipschitz.
		Then $w=|u|^*$ is globally $\norm{\nabla u}_\infty$-Lipschitz. Moreover,
		\[
		\int_{\R^N}w^2\dx=\int_{\R^N}|u|^2\dx,
		\qquad \norm{w}_\infty=\norm{u}_\infty,
		\]
		and
		\[
		\int_{\R^N}w^2\log w^2\dx
		=\int_{\R^N}|u|^2\log|u|^2\dx.
		\]
	\end{lemma}
	\par
	\begin{proof}
		The case $u\equiv0$ is trivial, so we assume that $u\not\equiv0$.
		For $t>0$, set $E_t=\{|u|>t\}$ and
		$R(t)=(|E_t|/|B_1|)^{1/N}$. The sets $E_t$ have finite measure because
		$u\in L^2(\R^N)$. By \eqref{eq:rearrangement-definition}, the profile
		of $w$ is
		\[
		w(r)=\sup\{t>0:R(t)>r\}\qquad(r\ge0).
		\]
		The function $R$ is nonincreasing, and $R(t)=0$ for
		$t\ge\norm{u}_\infty$, so that $w\le\norm{u}_\infty$.
		\par
		For $0<s<t<\norm{u}_\infty$, the Lipschitz bound gives
		\[
		E_t+B_{(t-s)/\norm{\nabla u}_\infty}\subset E_s.
		\]
		The sets $E_t$ and $B_{(t-s)/\norm{\nabla u}_\infty}$ are nonempty,
		bounded, and open. The boundedness of $E_t$ follows from
		Lemma~\ref{lem:height}.
		The Brunn--Minkowski inequality \cite[Theorem~4.1]{G}, in the
		equivalent form ${|U+V|^{1/N}\ge|U|^{1/N}+|V|^{1/N}}$ for nonempty bounded
		open sets $U,V\subset\R^N$ and their Minkowski sum
		$U+V=\{x+y:x\in U,\ y\in V\}$, therefore yields
		\begin{equation}\label{eq:radius-growth}
			R(s)\ge R(t)+\frac{t-s}{\norm{\nabla u}_\infty}.
		\end{equation}
		Suppose that, for some $0\le r_1<r_2$,
		\[
		w(r_1)-w(r_2)>\norm{\nabla u}_\infty(r_2-r_1).
		\]
		Then we can choose $s$ and $t$ such that
		\[
		w(r_2)<s<t<w(r_1),\qquad t-s>\norm{\nabla u}_\infty(r_2-r_1).
		\]
		Since $w\le\norm{u}_\infty$, we have $0<s<t<\norm{u}_\infty$, so
		\eqref{eq:radius-growth} applies to $s$ and $t$.
		By the definition of $w(r_1)$, there is $\tau>t$ such that
		$R(\tau)>r_1$, and hence $R(t)\ge R(\tau)>r_1$.
		Moreover, $R(s)\le r_2$, since otherwise the definition of $w(r_2)$
		would give $w(r_2)\ge s$. Therefore,
		\[
		r_2\ge R(s)\ge R(t)+\frac{t-s}{\norm{\nabla u}_\infty}
		>r_1+(r_2-r_1)=r_2,
		\]
		which is a contradiction.
		As $w$ is nonincreasing, its profile is
		$\norm{\nabla u}_\infty$-Lipschitz on $[0,\infty)$. Since
		$\bigl||x|-|y|\bigr|\le|x-y|$ for all $x,y\in\R^N$, the function $w$ is
		globally $\norm{\nabla u}_\infty$-Lipschitz.
		\par
		Equimeasurability gives $\|w\|_2=\|u\|_2$ and
		$\|w\|_\infty=\|u\|_\infty$. It also gives equality of the integrals
		of the positive and negative parts of the entropy integrands separately.
		The positive parts are integrable by Lemma~\ref{lem:height}, so the
		entropies agree even when they equal $-\infty$.
	\end{proof}
	\par
	\begin{lemma}\label{lem:comparison}
		Let $a\ge h>0$, and
		\[
		z(x):=\min\{h,(a-|x|)_+\}.
		\]
		Let $w\ge0$ be radial, nonincreasing, and globally $1$-Lipschitz,
		with $w(0)\le h$ and
		\[
		\int_{\R^N} w^2\dx=\int_{\R^N} z^2\dx.
		\]
		Let $\Psi\colon[0,\infty)\to\R$ be a continuous convex
		function of class $\mathcal C^1$ on $(0,\infty)$ with
		$\Psi(0)=0$. Then $\int_{\R^N}\Psi(w^2)\dx$ is well defined in
		$[-\infty,\infty)$ and
		\[
		\int_{\R^N}\Psi(w^2)\dx\le\int_{\R^N}\Psi(z^2)\dx.
		\]
		Moreover, if $\Psi$ is strictly convex, then equality holds if
		and only if $w=z$.
	\end{lemma}
	\par
	\begin{proof}
		Since $0\le w^2\le h^2$, convexity and $\Psi(0)=0$ give
		\[
		\Psi(w^2)
		\le\left(1-\frac{w^2}{h^2}\right)\Psi(0)
		+\frac{w^2}{h^2}\Psi(h^2)
		=\frac{\Psi(h^2)}{h^2}w^2.
		\]
		The right-hand side is integrable because $w^2\in L^1(\R^N)$.
		Thus the positive part of $\Psi(w^2)$ is integrable, and
		$\int_{\R^N}\Psi(w^2)\dx$ is well defined in $[-\infty,\infty)$.
		Moreover, $\Psi(z^2)$ is bounded and vanishes outside $B_a$,
		so its integral is finite.
		The conclusion is immediate if $w=z$ or if
		$\int_{\R^N}\Psi(w^2)\dx=-\infty$. We may therefore assume that
		$w\ne z$ and that both integrals are finite.
		\par
		We first compare $w$ with $z$.
		For $0\le r\le a-h$, we have $z(r)=h$ and
		$w(r)\le w(0)\le h$, so $w(r)-z(r)\le0$.
		On $[a-h,a]$, we have $z(r)=a-r$, and the $1$-Lipschitz bound on
		$w$ gives
		\[
		(w-z)(r_2)-(w-z)(r_1)
		=w(r_2)-w(r_1)+r_2-r_1\ge0
		\qquad(a-h\le r_1<r_2\le a).
		\]
		Thus $w-z$ is nondecreasing on this interval.
		For $r\ge a$, we have $z(r)=0$ and $w(r)-z(r)=w(r)\ge0$.
		Moreover, $w(a)>0$. Indeed, if $w(a)=0$, then $w(r)=0=z(r)$ for
		$r\ge a$, because $w$ is nonnegative and nonincreasing.
		On $[a-h,a]$, the difference $w-z$ is nondecreasing and vanishes at
		$a$, so it is nonpositive. Together with $w\le z$ on $[0,a-h]$,
		this gives $w\le z$ everywhere. Since
		$\int_{\R^N}w^2\dx=\int_{\R^N}z^2\dx$ and $w$ and $z$ are continuous,
		we get $w=z$, which is a contradiction.
		Hence $w-z$ is nonpositive at $a-h$ and positive at $a$. Since it is
		continuous and nondecreasing on $[a-h,a]$, there is $r_0\in[a-h,a)$
		such that $w(r_0)=z(r_0)$, $w\le z$ on $[0,r_0]$, and $w\ge z$ on
		$[r_0,\infty)$. Set $b=a-r_0=z(r_0)>0$.
		As $w$ is nonincreasing and $w(r_0)=b$,
		we obtain
		\begin{equation}\label{eq:crossing}
			z(r)\ge w(r)\ge b\quad(0\le r\le r_0),
			\qquad 0\le z(r)\le w(r)\le b\quad(r\ge r_0).
		\end{equation}
		\par
		Since $\Psi$ is convex, its derivative is nondecreasing on
		$(0,\infty)$, so that the continuous function
		$t\mapsto\Psi(t)-\Psi'(b^2)t$ is nonincreasing on $[0,b^2]$ and
		nondecreasing on $[b^2,\infty)$. Hence, by \eqref{eq:crossing}, at
		every point of $\R^N$,
		\begin{equation}\label{eq:pointwise-comparison}
			\Psi(z^2)-\Psi(w^2)\ge\Psi'(b^2)(z^2-w^2).
		\end{equation}
		Integrating \eqref{eq:pointwise-comparison} gives
		$\int_{\R^N}\Psi(w^2)\dx\le\int_{\R^N}\Psi(z^2)\dx$, since
		$\int_{\R^N}(z^2-w^2)\dx=0$.
		If $\Psi$ is strictly convex, then this monotonicity is strict,
		and the inequality \eqref{eq:pointwise-comparison} is strict at every
		point where $w\ne z$. Since $w$ and $z$ are continuous and $w\ne z$,
		this happens on a nonempty open set, and we get
		${\int_{\R^N}\Psi(w^2)\dx<\int_{\R^N}\Psi(z^2)\dx}$.
		Hence equality holds only if $w=z$.
	\end{proof}
	\par
	\rev{We next show that all optimizers of the endpoint Gagliardo--Nirenberg inequality \eqref{eq:GN} are cones.}
	\begin{proposition}[Equality in the endpoint Gagliardo--Nirenberg inequality]\label{prop:GN-optimizers}
		Let $N\ge1$ and let $u\in L^2(\R^N)$ be a nonzero, real-valued,
		globally Lipschitz function. Equality holds in \eqref{eq:GN} if and only if
		\[
		u(x)=\sigma\bigl(h-L|x-x_0|\bigr)_+\qquad(x\in\R^N)
		\]
		for some $h,L>0$, $x_0\in\R^N$ and $\sigma\in\{-1,1\}$.
	\end{proposition}
	\par 
	\begin{proof}
		Let $h=\|u\|_\infty$ and $L=\|\nabla u\|_\infty$. By Lemma~\ref{lem:height},
		there exists $x_0$ with $|u(x_0)|=h$. The Lipschitz bound gives
		\[
		|u(x)|\ge c(x):=(h-L|x-x_0|)_+\qquad\text{for every }x\in\R^N.
		\]
		By \eqref{eq:cone-mass}, ${\|c\|_2^2=L^{-N}(h/H_N)^{N+2}}$.
		Thus equality in \eqref{eq:GN} is equivalent to $\|u\|_2=\|c\|_2$.
		Since $|u|\ge c$ and both functions are continuous, equality of their
		$L^2$ norms forces $|u|=c$ everywhere. The function $u$ then has constant
		sign on the connected ball $B_{h/L}(x_0)$. Conversely, for $u=\pm c$ we have
		$\|u\|_\infty=h$ and $\|\nabla u\|_\infty=L$, so the formula for
		$\|c\|_2^2$ gives equality in \eqref{eq:GN}.
	\end{proof}
	\par
	\section{The sharp logarithmic inequality}\label{sec:sharp-proof}
	We first prove Theorem~\ref{thm:logarithmic}. We then state the
	inequality at arbitrary mass, describe the admissible class, and show how
	the case $N=1$ can be proved by means of Fujita's inequality \cite{Fujita2011}.
	\par
	\begin{proof}[Proof of Theorem~\ref{thm:logarithmic}]
		Let $L=\|\nabla u\|_\infty>0$, $\lambda=L^{2/(N+2)}$, and
		$v(x)=\lambda^{-N/2}u(x/\lambda)$. By \eqref{eq:scaling} with
		$t=1/\lambda$, we have $\|v\|_2=1$,
		$\|\nabla v\|_\infty=1$, and $\E(v)=\E(u)-N\log\lambda$.
		By Lemmas~\ref{lem:height} and~\ref{lem:rearrangement}, $w=|v|^*$
		is radial, nonincreasing, and globally $1$-Lipschitz, with $w(0)\le H_N$ by
		\eqref{eq:peak-bound}. Moreover,
		\[
		\int_{\R^N} w^2\dx=\int_{\R^N} Z^2\dx=1,
		\qquad \E(w)=\E(v).
		\]
		Apply Lemma~\ref{lem:comparison} with $h=a=H_N$ and
		$\Psi(t)=t\log t$ extended continuously at zero. It yields
		$\E(v)\le\E(Z)=C_N$ by \eqref{eq:cone-log}, including the case
		$\E(v)=-\infty$. Thus
		\[
		\E(u)=\E(v)+N\log\lambda
		\le C_N+\frac{2N}{N+2}\log L,
		\]
		which proves \eqref{eq:sharp}.
		If equality holds, the strict convexity of $\Psi$ implies $w=Z$.
		{\color{black} Thus $\|v\|_\infty=w(0)=H_N$. As $\|v\|_2=\|\nabla v\|_\infty=1$,
			$v$ attains equality in \eqref{eq:GN}. By Proposition~\ref{prop:GN-optimizers},
			$v$ is a signed translate of $Z$.}
		Since $u(x)=\lambda^{N/2}v(\lambda x)$, $u$ has the form
		\eqref{eq:extremals}. Conversely, if $u$ is of the
		form \eqref{eq:extremals}, then $v$ is a signed translate of $Z$, so that
		$\E(v)=\E(Z)=C_N$ by \eqref{eq:cone-log}, and equality holds in
		\eqref{eq:sharp}. In particular, the constant $C_N$ is optimal.
		It remains to prove that $C_N<-N/(N+2)$.
		Since $|x|\le\sum_{i=1}^N|x_i|$ for every $x\in\R^N$, the ball $B_1$
		contains the set $\{x\in\R^N:\sum_{i=1}^N|x_i|<1\}$. This set is the
		union of $2^N$ congruent copies of the simplex
		$\{x\in\R^N:x_i\ge0\ (i=1,\ldots,N),\ x_1+\cdots+x_N<1\}$, whose measure
		is $1/N!$, and these copies overlap only in sets of measure zero.
		Hence $|B_1|\ge2^N/N!$, and the formula for $C_N$ implies
		\[
		C_N\le\frac{2}{N+2}\log\frac{(N+2)!}{2^{N+1}}
		-2\sum_{j=3}^{N+2}\frac1j.
		\]
		Since $\log\frac k2=\sum_{j=2}^{k-1}\log\bigl(1+\frac1j\bigr)
		<\sum_{j=2}^{k-1}\frac1j$ for $k\ge3$, we have
		\begin{align*}
			\log\frac{(N+2)!}{2^{N+1}}=\sum_{k=3}^{N+2}\log\frac{k}{2}
			&<\sum_{k=3}^{N+2}\sum_{j=2}^{k-1}\frac1j
			=\sum_{j=2}^{N+1}\frac{N+2-j}{j}\\
			&=(N+2)\sum_{j=2}^{N+1}\frac1j-N
			=(N+2)\sum_{j=3}^{N+2}\frac1j-\frac N2.
		\end{align*}
		Inserting this into the bound for $C_N$, we obtain
		$C_N<-N/(N+2)$.
		This completes the proof.
	\end{proof}
	\begin{corollary}[The $L^2$-inequality at arbitrary mass]\label{cor:l2-log}
		Let $N\ge1$ and let $u\not\equiv0$ be globally
		Lipschitz, with $M=\int_{\R^N}|u|^2\,dx<\infty$. Then
		\begin{equation}\label{eq:unnormalized-log}
			\frac1M\int_{\R^N}|u|^2\log\frac{|u|^2}{M}\,dx
			\le\frac{N}{N+2}\log\frac{\|\nabla u\|_\infty^2}{M}+C_N.
		\end{equation}
		The integral is well defined in $[-\infty,\infty)$, and the constant
		$C_N$ is optimal. Equality holds if and only if, for some
		$x_0\in\R^N$ and $\sigma\in\{-1,1\}$,
		\begin{equation}\label{eq:l2-cones}
			u(x)=\sigma\|\nabla u\|_\infty
			\left[H_N\left(\frac{M}{\|\nabla u\|_\infty^2}\right)^{1/(N+2)}
			-|x-x_0|\right]_+.
		\end{equation}
	\end{corollary}
	\par
	\begin{proof}
		Apply Theorem~\ref{thm:logarithmic} to $u/\sqrt M$, whose gradient
		norm is $\|\nabla u\|_\infty/\sqrt M$. This gives \eqref{eq:unnormalized-log}.
		Multiplying the normalized extremals by $\sqrt M$ gives \eqref{eq:l2-cones}.
	\end{proof}
	\begin{remark}\label{rem:admissible-class}
		The hypotheses of Theorem~\ref{thm:logarithmic} imply neither
		$u\in W^{1,2}(\R^N)$ nor $\E(u)>-\infty$. Indeed, let
		$a_j=j^{-1/(N+1)}$ and $x_j=3je_1$ for $j\ge1$. The cones
		$z_{a_j}(\cdot-x_j)$ have pairwise disjoint supports, so their sum
		$f$ is also their pointwise supremum and hence globally
		$1$-Lipschitz. By \eqref{eq:cone-mass},
		\[
		\int_{\R^N}f^2\dx=H_N^{-(N+2)}\sum_{j\ge1}a_j^{N+2}<\infty,
		\qquad
		\int_{\R^N}|\nabla f|^2\dx=|B_1|\sum_{j\ge1}a_j^N=\infty,
		\]
		and $\E(f)$ is finite by \eqref{eq:cone-log}, because
		$\sum_ja_j^{N+2}|\log a_j|<\infty$. Thus $u=f/\|f\|_2$ satisfies the
		hypotheses of Theorem~\ref{thm:logarithmic} and $\E(u)>-\infty$, but
		$u\notin W^{1,2}(\R^N)$. On the other hand, the function
		${g(x)=(e+|x|)^{-N/2}/\log(e+|x|)}$ is globally Lipschitz and belongs
		to $L^2(\R^N)$, whereas
		\[
		g^2\log g^2\le-\frac{N}{(e+|x|)^N\log(e+|x|)}
		\qquad\text{in }\R^N,
		\]
		and the right-hand side is not integrable. Hence
		$\E(g/\|g\|_2)=-\infty$.
	\end{remark}
	\begin{remark}\label{rem:one-dimensional}
		In dimension $N=1$, the inequality \eqref{eq:sharp} can be deduced
		from Fujita's inequality \cite{Fujita2011}. Indeed, let $u$ be as in
		Theorem~\ref{thm:logarithmic} with $N=1$, fix $\varepsilon>0$, set
		$g=(|u|-\varepsilon)_+$ and $L=\|u'\|_\infty$, and let $I$ be a
		component of $\{g>0\}$. This interval is bounded since $u$ vanishes at
		infinity. As $g$ is $L$-Lipschitz and vanishes at both endpoints, the
		change of variable $dy=dt/g(t)$ maps $I$ onto $\R$. For
		$f(y)=\log g(t(y))$ we have $\|f'\|_\infty\le L$,
		$\int_{\R}e^f\,dy=|I|$, and $e^{3f}\,dy=g^2\,dt$. Since $f$ is
		Lipschitz and $e^f\in L^1(\R)$, \cite[Theorem~2.4]{Fujita2011}, applied
		in dimension one with $\alpha=1$ and $\beta=3$, gives
		\[
		\int_I g^2\log g^2\,dt\le \frac{2m_I}{3}
		\left(\log\frac{3L}{2e}+\log m_I\right),\qquad m_I=\int_I g^2\,dt.
		\]
		Since $m_I\le1$, we have $m_I\log m_I\le0$. Summing over the
		components $I$, we get
		\[
		\int_{\R}g^2\log g^2\,dt\le\frac23\|g\|_2^2\log\frac{3L}{2e}.
		\]
		As $\varepsilon\to0^+$, we have $\|g\|_2\to\|u\|_2=1$ by monotone
		convergence. If $\E(u)$ is finite, the left-hand side converges to
		$\E(u)$ by dominated convergence, because $-s^2\log s^2$ is increasing
		on $[0,e^{-1/2}]$ and $\{|u|>e^{-1/2}\}$ has finite measure. This gives
		\eqref{eq:sharp}, since $C_1=\frac23\log(3/(2e))$. If
		$\E(u)=-\infty$, there is nothing to prove.
	\end{remark}
	\section{The deficit and quantitative stability}\label{sec:stability}
	\par
	In this section we study the deficit \eqref{eq:deficit}. We first prove a sharp
	upper bound for the entropy under a height constraint, which gives the recovery estimates in
	Proposition~\ref{prop:centered-stability}. A calibration and a
	compactness argument then yield the quadratic stability in
	Proposition~\ref{prop:quadratic-normalized}, and we show by an example
	that the exponent $2$ is optimal.
	\par
	We shall use the following consequence of \eqref{eq:GN}: if $v$ is globally
	$1$-Lipschitz and $\|v\|_2=1$, then $\|v\|_\infty\le H_N$.
	\rev{For $h>0$ and $R\ge0$, we define}
	\begin{equation*}
		\rev{T_{h,R}(x):=\min\{h,(R+h-|x|)_+\}\qquad(x\in\R^N).}
	\end{equation*}
	
	\begin{lemma}\label{prop:height-envelope}
		\rev{For every $0<h\le H_N$ there is a unique $R_h\ge0$ such that $\|T_{h,R_h}\|_2^2=1$. Moreover, $R_h>0$ for $0<h<H_N$,
			$R_h\to0$ as $h\to H_N^-$, and $R_{H_N}=0$.}
	\end{lemma}
	\par
	\begin{proof}
		For $h>0$ and $R\ge0$, \rev{let $M(h,R)=\|T_{h,R}\|_2^2$.}
		Polar coordinates and the
		substitution $s=R+h-r$ give
		\begin{equation}\label{eq:capped-mass}
			M(h,R)=|B_1|h^2R^N+N|B_1|\int_0^hs^2(R+h-s)^{N-1}\,ds.
		\end{equation}
		For fixed
		$h$, both terms in \eqref{eq:capped-mass} are continuous in $R$,
		the first one is strictly increasing
		and the second is nondecreasing, so $M(h,\cdot)$ is
		continuous and strictly
		increasing. Moreover, \eqref{eq:cone-mass} gives
		\[
		M(h,0)=\|z_h\|_2^2=(h/H_N)^{N+2}\le1
		\qquad(0<h\le H_N),
		\]
		with equality only for $h=H_N$, and
		$M(h,R)\ge|B_1|h^2R^N\to\infty$ as $R\to\infty$. Therefore, there is a unique
		$R_h\ge0$ such that $M(h,R_h)=1$. Moreover, $R_h>0$ if $h<H_N$, and
		$R_{H_N}=0$.
		Since the second term in \eqref{eq:capped-mass} is at least
		$M(h,0)$, we also have
		\[
		|B_1|h^2R_h^N\le M(h,R_h)-M(h,0)=1-(h/H_N)^{N+2},
		\]
		so that $R_h\to0$ as $h\to H_N^-$.
	\end{proof}
	\par
	\rev{From now on, for $0<h\le H_N$, we set}
	\begin{equation}\label{def:entropy-height-function}
		\rev{T_h:=T_{h,R_h},\qquad\Lambda(h):=\E(T_h).}
	\end{equation}
	\par
	\begin{lemma}\label{lem:entropy-height-bound}
		\rev{Let $0<h\le H_N$. Every globally $1$-Lipschitz function
			$v$ with $\|v\|_2=1$ and $\|v\|_\infty\le h$ satisfies}
		\begin{equation}\label{eq:height-envelope}
			\rev{\E(v)\le\Lambda(h),}
		\end{equation}
		\rev{and equality holds for $v=T_h$.
			The function $\Lambda$ is strictly
			increasing on $(0,H_N]$, and $\Lambda(H_N)=C_N$.}
	\end{lemma}
	\par
	\begin{proof}
		Let $v$ be globally
		$1$-Lipschitz with $\|v\|_2=1$ and $\|v\|_\infty\le h$, and set
		$w=|v|^*$. By Lemma~\ref{lem:rearrangement}, the function
		$w$ is radial, nonincreasing, and globally $1$-Lipschitz. Moreover,
		\[
		\|w\|_2=1,\qquad w(0)=\|w\|_\infty=\|v\|_\infty\le h,
		\qquad\E(w)=\E(v),
		\]
		where both entropies may be equal to $-\infty$. Thus $w$
		satisfies the hypotheses of Lemma~\ref{lem:comparison} with
		$a=R_h+h$ and $z=T_h$. Applying
		this lemma with $\Psi(t)=t\log t$, we
		obtain
		\[
		\E(v)=\E(w)\le\E(T_h)=\Lambda(h),
		\]
		with equality if and only if $w=T_h$. The function $T_h$ is globally
		$1$-Lipschitz, being the minimum of two globally $1$-Lipschitz
		functions. Moreover, $\|T_h\|_2=1$ and $\|T_h\|_\infty=h$. Thus $T_h$
		is admissible and, by the definition of $\Lambda(h)$, attains
		equality in \eqref{eq:height-envelope}.
		\par
		Next, let $0<h_1<h_2\le H_N$. \rev{Applying Lemma~\ref{lem:comparison} again to $w=T_{h_1}$ with $h=h_2$,
			$a=R_{h_2}+h_2$, and $z=T_{h_2}$, we obtain
			$\Lambda(h_1)<\Lambda(h_2)$, since $T_{h_1}\ne T_{h_2}$.
			Finally, $T_{H_N}=Z$ because $R_{H_N}=0$ by Lemma~\ref{prop:height-envelope}. Therefore,} $\Lambda(H_N)=\E(Z)=C_N$ by \eqref{eq:cone-log}.
	\end{proof}
	\par
	\begin{lemma}
		\label{prop:height-asymptotics}
		As $h\to H_N^-$, it holds that
		\begin{equation}\label{eq:height-asymptotics}
			C_N-\Lambda(h)=\kappa_N(H_N-h)^{N+1}
			+o\bigl((H_N-h)^{N+1}\bigr),
		\end{equation}
		where 
		\begin{equation*}
			\kappa_N=\frac{4|B_1|H_N}{N+1}
			\left(\sum_{j=1}^{N+1}\frac1j-1\right)>0.
		\end{equation*}
	\end{lemma}
	\par
	\begin{proof}
		Throughout the proof, $0<h<H_N$, and we write $R=R_h$ and $A=R+h$.
		By Lemma~\ref{prop:height-envelope}, $R>0$, and $R\to0$ and
		$A\to H_N$ as $h\to H_N^-$.
		\par
		We compare $T_h$ with the cone \rev{$z_A(x)=(A-|x|)_+$}. Since $h=A-R$,
		\[
		T_h=z_A\quad\text{in }\R^N\setminus B_R,
		\qquad
		T_h=A-R\le z_A\quad\text{in }B_R.
		\]
		Set
		\[
		m=\int_{\R^N}\bigl(z_A^2-T_h^2\bigr)\dx
		=\int_{B_R}\bigl((A-|x|)^2-(A-R)^2\bigr)\dx.
		\]
		A direct computation in polar coordinates gives
		\begin{equation}\label{eq:mass-expansion}
			m=\frac{2|B_1|A}{N+1}R^{N+1}
			-\frac{2|B_1|}{N+2}R^{N+2}.
		\end{equation}
		By \eqref{eq:cone-mass} and $\|T_h\|_2=1$,
		\begin{equation}\label{eq:capped-mass-identity}
			\left(\frac{A}{H_N}\right)^{N+2}=1+m.
		\end{equation}
		\par
		We first expand $A$, $h$, and $m$ in terms of $R$.
		Since $m\ge0$, \eqref{eq:capped-mass-identity} gives
		\[
		0\le A-H_N=H_N\bigl((1+m)^{1/(N+2)}-1\bigr)\le\frac{H_N}{N+2}\,m.
		\]
		As $A\to H_N$, \eqref{eq:mass-expansion} yields $m=O(R^{N+1})$,
		and therefore
		\begin{equation}\label{eq:outer-radius-expansion}
			A-H_N=O(R^{N+1}),\qquad
			H_N-h=R-(A-H_N)=R+O(R^{N+1}).
		\end{equation}
		In particular,
		\begin{equation}\label{eq:radius-height}
			R^{N+1}=(H_N-h)^{N+1}\bigl(1+o(1)\bigr).
		\end{equation}
		Moreover, inserting $A=H_N+O(R^{N+1})$ into
		\eqref{eq:mass-expansion}, we get
		\begin{equation}\label{eq:m-expansion}
			m=\frac{2|B_1|H_N}{N+1}R^{N+1}+O(R^{N+2}).
		\end{equation}
		\par
		Next, we expand $\E(z_A)$. By \eqref{eq:cone-log},
		\eqref{eq:capped-mass-identity}, and the expansion
		$\log(1+t)=t+O(t^2)$ as $t\to0$,
		\begin{equation}\label{eq:cone-mass-expansion}
			\E(z_A)=(1+m)\left(C_N+\frac2{N+2}\log(1+m)\right)
			=C_N+\left(C_N+\frac2{N+2}\right)m+O(m^2).
		\end{equation}
		\par
		We now compare $\E(z_A)$ with $\Lambda(h)=\E(T_h)$. Since $T_h=z_A$
		outside $B_R$ and $T_h=h$ in $B_R$,
		\[
		\E(z_A)-\Lambda(h)
		=\int_{B_R}\bigl(z_A^2\log z_A^2-h^2\log h^2\bigr)\dx.
		\]
		In $B_R$ we have $h^2\le z_A^2\le A^2$, and
		\eqref{eq:outer-radius-expansion} gives $h^2=H_N^2+O(R)$ and
		$A^2=H_N^2+O(R)$. Since the derivative $\log t+1$ of
		$t\mapsto t\log t$ is Lipschitz in a neighborhood of $t=H_N^2$, the
		mean value theorem gives, for every $x\in B_R$,
		\[
		z_A^2\log z_A^2-h^2\log h^2
		=\bigl(2\log H_N+1+O(R)\bigr)\bigl(z_A^2-h^2\bigr),
		\]
		where the $O(R)$ term is uniform in $x$. Since $z_A^2-h^2\ge0$ in
		$B_R$, integration over $B_R$ yields
		\begin{equation}\label{eq:removed-logarithmic-integral}
			\E(z_A)-\Lambda(h)
			=(2\log H_N+1)m+O(Rm).
		\end{equation}
		\par
		Subtracting \eqref{eq:cone-mass-expansion} from
		\eqref{eq:removed-logarithmic-integral}, we get
		\[
		C_N-\Lambda(h)
		=\left(2\log H_N+1-C_N-\frac2{N+2}\right)m
		+O(Rm)+O(m^2).
		\]
		By the formula for $C_N$ in Theorem~\ref{thm:logarithmic}, the coefficient of $m$ is equal to
		\begin{equation}\label{eq:coefficient}
			2\log H_N+1-C_N-\frac2{N+2}=
			2\sum_{j=3}^{N+2}\frac1j+1-\frac2{N+2}
			=2\left(\sum_{j=1}^{N+1}\frac1j-1\right).
		\end{equation}
		Together with \eqref{eq:m-expansion}, this gives
		\[
		C_N-\Lambda(h)
		=\frac{4|B_1|H_N}{N+1}
		\left(\sum_{j=1}^{N+1}\frac1j-1\right)R^{N+1}
		+O(R^{N+2})
		=\kappa_NR^{N+1}+o(R^{N+1}).
		\]
		By \eqref{eq:radius-height}, we get \eqref{eq:height-asymptotics}.
	\end{proof}
	\par
	\rev{Let $u\colon\R^N\to\R$ be globally Lipschitz with $\|u\|_2=1$ and
		$\E(u)>-\infty$. We define a \emph{normalization} of $u$ by}
	\begin{equation}\label{eq:center-normalize}
		\rev{v(x)=\sigma\lambda^{-N/2}u\Bigl(x_0+\frac{x}{\lambda}\Bigr),
			\qquad\text{where }\lambda=\|\nabla u\|_\infty^{2/(N+2)}.}
	\end{equation}
	\rev{Here $x_0$ is a maximum point of $|u|$ and $\sigma$
		is the sign of $u(x_0)$. By Lemma~\ref{lem:height}, such a point exists and
		$\|\nabla u\|_\infty>0$, so that $v$ is well defined. By \eqref{eq:scaling}
		with $t=1/\lambda$ and \eqref{eq:deficit}, we have
		$\|v\|_2=\|\nabla v\|_\infty=1$ and $\delta(v)=\delta(u)$, and the choice of
		$x_0$ and $\sigma$ gives $v(0)=\|v\|_\infty$.}
	\par
	\begin{proposition}[Stability after normalization]\label{prop:centered-stability}
		\rev{There is a constant $K_N>0$ such that, for every globally Lipschitz
			function $u$ with $\|u\|_2=1$ and $\E(u)>-\infty$ and every
			normalization $v$ of $u$,}
		\begin{align}
			0\le H_N-\|v\|_\infty
			&\le K_N\delta(u)^{1/(N+1)},\label{eq:height-rate}\\
			\|v-Z\|_2
			&\le K_N\delta(u)^{1/(2N+2)},\label{eq:L2-rate}\\
			\|v-Z\|_\infty
			&\le K_N\delta(u)^{1/((N+1)(N+2))}.
			\label{eq:uniform-rate}
		\end{align}
		The exponent $1/(N+1)$ in \eqref{eq:height-rate} cannot be replaced
		by any larger exponent.
	\end{proposition}
	\par
	\begin{proof}
		We first prove \eqref{eq:height-rate}. Set $h=\|v\|_\infty=v(0)>0$.
		By \eqref{eq:GN}, we have $h\le H_N$.
		Lemma~\ref{lem:entropy-height-bound} gives
		$\E(v)\le\Lambda(h)$, and therefore
		\begin{equation}\label{eq:deficit-height}
			\delta(u)=C_N-\E(v)\ge C_N-\Lambda(h).
		\end{equation}
		We claim that there is a constant $c_0>0$ such that
		\begin{equation}\label{eq:height-local}
			C_N-\Lambda(t)\ge c_0(H_N-t)^{N+1}
			\qquad\text{for all }t\in(0,H_N].
		\end{equation}
		Indeed, by \eqref{eq:height-asymptotics} there is
		$\varepsilon\in(0,H_N)$ such that
		\[
		C_N-\Lambda(t)\ge\frac{\kappa_N}2(H_N-t)^{N+1}
		\qquad\text{for all }t\in[H_N-\varepsilon,H_N].
		\]
		If $0<t<H_N-\varepsilon$, by Lemma~\ref{lem:entropy-height-bound}, the strict monotonicity of $\Lambda$ and
		$\Lambda(H_N)=C_N$ give
		\[
		C_N-\Lambda(t)\ge C_N-\Lambda(H_N-\varepsilon)
		\ge\frac{C_N-\Lambda(H_N-\varepsilon)}{H_N^{N+1}}(H_N-t)^{N+1},
		\]
		and $C_N-\Lambda(H_N-\varepsilon)>0$. This proves
		\eqref{eq:height-local}.
		Combining \eqref{eq:deficit-height} and \eqref{eq:height-local}
		with $t=h$, we obtain
		\[
		0\le H_N-h\le c_0^{-1/(N+1)}\delta(u)^{1/(N+1)},
		\]
		which is \eqref{eq:height-rate}.
		\par
		Next, we prove \eqref{eq:L2-rate}.
		Since $v(0)=h$ and $v$ is globally $1$-Lipschitz, we have
		$v\ge z_h\ge0$ in $B_h$ and $z_h=0$ outside $B_h$, where $z_h(x)=(h-|x|)_+$. Hence
		$(v-z_h)^2\le v^2-z_h^2$ in $\R^N$.
		Similarly, $(Z-z_h)^2\le Z^2-z_h^2$, because $0\le z_h\le Z$.
		By \eqref{eq:cone-mass}, both $\|v-z_h\|_2^2$ and $\|Z-z_h\|_2^2$ are
		at most $1-(h/H_N)^{N+2}$, and the triangle inequality yields
		\begin{equation}\label{eq:exact-L2-modulus}
			\|v-Z\|_2\le2\sqrt{1-(h/H_N)^{N+2}}
			\le2\sqrt{\frac{N+2}{H_N}(H_N-h)},
		\end{equation}
		where we used $1-s^{N+2}\le(N+2)(1-s)$ for $s\in[0,1]$.
		Now \eqref{eq:exact-L2-modulus} and
		\eqref{eq:height-rate} give \eqref{eq:L2-rate}.
		\par
		To prove \eqref{eq:uniform-rate}, we note that $v-Z$ belongs to
		$L^2(\R^N)$ and is globally $2$-Lipschitz. Hence \eqref{eq:GN},
		\eqref{eq:exact-L2-modulus}, and \eqref{eq:height-rate} give
		\begin{equation*}
			\|v-Z\|_\infty
			\le H_N\,2^{N/(N+2)}\|v-Z\|_2^{2/(N+2)}
			\le C\delta(u)^{1/((N+1)(N+2))},
		\end{equation*}
		where $C>0$ depends only on $N$. This proves \eqref{eq:uniform-rate}.
		Choosing $K_N$ as the maximum of the constants in the three estimates,
		we obtain \eqref{eq:height-rate}, \eqref{eq:L2-rate}, and
		\eqref{eq:uniform-rate} with the same constant.
		\par
		Finally, we prove the optimality of the exponent in
		\eqref{eq:height-rate}. Let $0<h<H_N$.
		\rev{By
			the definition of $T_h$ in \eqref{def:entropy-height-function} and Lemma~\ref{prop:height-envelope}, we infer that $T_h$ is a normalization of itself, obtained from
			\eqref{eq:center-normalize} with $x_0=0$.} Moreover, by Lemma~\ref{lem:entropy-height-bound}, it holds that
		\[
		\delta(T_h)=C_N-\E(T_h)=C_N-\Lambda(h),
		\]
		and
		Lemma~\ref{prop:height-asymptotics} gives
		\[
		\delta(T_h)=\kappa_N(H_N-h)^{N+1}\bigl(1+o(1)\bigr)
		\qquad\text{as }h\to H_N^-.
		\]
		Thus $\delta(T_h)\to0$ and
		\[
		\lim_{h\to H_N^-}
		\frac{H_N-\|T_h\|_\infty}{\delta(T_h)^{1/(N+1)}}
		=\kappa_N^{-1/(N+1)}>0.
		\]
		Hence, for every $\alpha>1/(N+1)$, the quotient
		$(H_N-\|T_h\|_\infty)/\delta(T_h)^{\alpha}$ tends to infinity as
		$h\to H_N^-$,
		so \eqref{eq:height-rate} fails for every exponent larger than
		$1/(N+1)$.
	\end{proof}
	\par
	If $\|u_j\|_2=\|\nabla u_j\|_\infty=1$ and $\delta(u_j)\to0$ as $j\to\infty$,
	then, by Proposition~\ref{prop:centered-stability}, there are
	$x_j\in\R^N$ and $\sigma_j\in\{-1,1\}$ such that
	$\sigma_ju_j(x_j+\cdot)\to Z$ in $L^2(\R^N)$ and uniformly in $\R^N$.
	We now use this qualitative
	information to prove the quadratic remainder estimate. 
	\par
	In the rest of this section, $\partial_r$ denotes the outward radial
	derivative, $\mathbb S^{N-1}$ is the unit sphere with surface measure
	$d\theta$, and $\nabla_{\mathbb S^{N-1}}$ is the tangential gradient on
	$\mathbb S^{N-1}$. We set
	\begin{equation}\label{eq:calibration-F}
		F(t)=
		\begin{cases}
			t^2\log t^2-\mu t^2,&\text{if }t\ne0,\\
			0,&\text{if }t=0,
		\end{cases}
	\end{equation}
	where \rev{$\mu=C_N+2/(N+2)$}, and
	\begin{equation}\label{eq:calibration-remainder}
		R_F(s,t)=F(s+t)-F(s)-F'(s)t\qquad(s,t\in\R).
	\end{equation}
	The function $F$ is even and belongs to $\mathcal C^1(\R)$, with
	\begin{equation}\label{eq:calibration-derivative}
		F'(t)=2t\bigl(\log t^2+1-\mu\bigr)\quad(t\ne0),\qquad F'(0)=0.
	\end{equation}
	\rev{Moreover, $F''(t)=2(\log t^2+3-\mu)$ for $t\ne0$. Since the logarithmic
		singularity of $F''$ at zero is integrable, $F'$ is locally absolutely
		continuous. Let $s\in\R$ and $t\ne0$. Writing $g(\tau)=F(s+\tau t)$ for
		$\tau\in[0,1]$, we get}
	\begin{equation}\label{eq:remainder-formula}
		\begin{aligned}
			R_F(s,t)=g(1)-g(0)-g'(0)&=\rev{\int_0^1\bigl(g'(\xi)-g'(0)\bigr)\,d\xi}
			=\rev{t^2\int_0^1\!\!\int_0^\xi F''(s+\tau t)\,d\tau\,d\xi}\\
			&=\rev{t^2\int_0^1F''(s+\tau t)\Bigl(\int_\tau^1d\xi\Bigr)d\tau}
			=\rev{t^2\int_0^1(1-\tau)F''(s+\tau t)\,d\tau.}
		\end{aligned}
	\end{equation}
	\rev{For $t=0$, we have $R_F(s,0)=0$.}
	We define the \emph{weight}
	\begin{equation}\label{eq:calibration-weight}
		\omega(r)=r^{1-N}\int_0^rs^{N-1}F'(H_N-s)\,ds\qquad(0<r\le H_N).
	\end{equation}
	Since $F'$ is continuous, $\omega\in\mathcal C^1((0,H_N])$ and
	\begin{equation}\label{eq:calibration-ode}
		\omega'(r)+\frac{N-1}{r}\omega(r)=F'(H_N-r)\qquad(0<r\le H_N).
	\end{equation}
	When $N=1$, the radial derivative is
	$\partial_rw(x)=\frac{x}{|x|}w'(x)$ for $x\ne0$, and integrals over
	$\mathbb S^0=\{-1,1\}$ are sums over these two points.
	\par
	\begin{lemma} 
		\label{lem:logarithmic-calibration}
		The following statements hold:
		\begin{enumerate}[label=\textnormal{(\roman*)}]
			\item The function $\omega$ extends to a $\mathcal C^1$ function on
			$[0,H_N]$ with $\omega(0)=0$. Moreover, $\omega>0$ on $(0,H_N)$,
			$\omega(H_N)=0$, $F'(H_N)>0$, and
			$\omega(r)=F'(H_N)\,r/N+O(r^2)$ as $r\to0^+$.
			\item Let $v$ be globally Lipschitz with $\|v\|_2=\|\nabla v\|_\infty=1$ and $\E(v)>-\infty$, and let $w=v-Z$. Then
			\begin{equation}\label{eq:calibration-identity}
				\delta(v)=
				\int_{B_{H_N}}\omega(|x|)\partial_rw\dx
				-\int_{B_{H_N}}R_F(Z,w)\dx
				-\int_{\R^N\setminus B_{H_N}}F(v)\dx,
			\end{equation}
			and
			\begin{equation}\label{eq:active-gradient-constraint}
				2\partial_rw\ge|\nabla w|^2\quad\text{a.e. in }B_{H_N},
				\qquad
				\int_{B_{H_N}}\omega\,\partial_rw\dx\ge\frac12\int_{B_{H_N}}\omega|\nabla w|^2\dx.
			\end{equation}
		\end{enumerate}
	\end{lemma}
	\par
	\begin{proof}
		\textup{(i)} We first show that
		\begin{equation}\label{eq:calibration-zero-mean}
			\int_0^{H_N}r^{N-1}F'(H_N-r)\,dr=0.
		\end{equation}
		By \eqref{eq:cone-mass} and \eqref{eq:cone-log}, for every $A>0$,
		\[
		\int_{\R^N}F(z_A)\dx=\E(z_A)-\mu\|z_A\|_2^2
		=\left(\frac{A}{H_N}\right)^{N+2}\left(C_N-\mu+2\log\frac{A}{H_N}\right).
		\]
		Since $\mu=C_N+2/(N+2)$, the derivative of the right-hand side with
		respect to $A$ vanishes at $A=H_N$. On the other hand, the left-hand
		side is equal to $N|B_1|\int_0^AF(A-r)r^{N-1}\,dr$. Since
		$F\in\mathcal C^1(\R)$ and $F(0)=0$, its derivative with respect to
		$A$ is $N|B_1|\int_0^AF'(A-r)r^{N-1}\,dr$. Taking $A=H_N$, we obtain
		\eqref{eq:calibration-zero-mean}.
		\par
		Next, \eqref{eq:coefficient} and \rev{the definition of $\mu$} give
		$\log H_N^2+1-\mu>0$.
		Hence $F'(H_N)>0$ by \eqref{eq:calibration-derivative}, and
		$r_*=H_N-e^{(\mu-1)/2}$ belongs to $(0,H_N)$. By
		\eqref{eq:calibration-derivative}, $F'(H_N-r)>0$ for $0\le r<r_*$ and
		$F'(H_N-r)<0$ for $r_*<r<H_N$. Therefore, the function
		\[
		r^{N-1}\omega(r)=\int_0^rs^{N-1}F'(H_N-s)\,ds
		\]
		is strictly increasing on $[0,r_*]$ and strictly decreasing on
		$[r_*,H_N]$. Since it vanishes at $r=0$ and, by
		\eqref{eq:calibration-zero-mean}, at $r=H_N$, it is positive on
		$(0,H_N)$. Thus $\omega>0$ on $(0,H_N)$ and $\omega(H_N)=0$.
		\par
		Near $r=0$, the function $s\mapsto F'(H_N-s)$ is smooth, so
		$F'(H_N-s)=F'(H_N)+O(s)$ and
		\[
		\omega(r)=r^{1-N}\int_0^rs^{N-1}\bigl(F'(H_N)+O(s)\bigr)\,ds
		=\frac{F'(H_N)}Nr+O(r^2)\qquad\text{as }r\to0^+.
		\]
		In particular, $\omega$ extends continuously to $[0,H_N]$ with $\omega(0)=0$
		and $\omega'(0)=F'(H_N)/N$. By \eqref{eq:calibration-ode},
		\[
		\omega'(r)=F'(H_N-r)-(N-1)\frac{\omega(r)}r
		\to F'(H_N)-\frac{N-1}NF'(H_N)=\omega'(0)
		\qquad\text{as }r\to0^+,
		\]
		so the extension belongs to $\mathcal C^1([0,H_N])$.
		\par
		\textup{(ii)} Since $\|\nabla v\|_\infty=1$ and $\|v\|_2=\|Z\|_2=1$,
		the definition \eqref{eq:deficit} and $\E(Z)=C_N$ give
		\[
		\delta(v)=\E(Z)-\E(v)
		=\int_{\R^N}\bigl(F(Z)-F(v)\bigr)\dx.
		\]
		Here $F(v)\in L^1(\R^N)$, because $v\in L^2(\R^N)$ and $\E(v)$ is
		finite by Lemma~\ref{lem:height} and the assumption $\E(v)>-\infty$. Since $Z=0$ outside $B_{H_N}$ and
		$F(0)=0$, the definition \eqref{eq:calibration-remainder} yields
		\begin{equation}\label{eq:calibration-split}
			\delta(v)=-\int_{B_{H_N}}F'(Z)w\dx-\int_{B_{H_N}}R_F(Z,w)\dx
			-\int_{\R^N\setminus B_{H_N}}F(v)\dx.
		\end{equation}
		All integrands over $B_{H_N}$ are bounded.
		\par
		Consider the vector field $X(x)=\omega(|x|)x/|x|$ on
		$\overline{B_{H_N}}$, with $X(0)=0$. By \textup{(i)}, $X$ is Lipschitz
		and vanishes on $\partial B_{H_N}$. By \eqref{eq:calibration-ode},
		\[
		\diver X=\omega'(|x|)+\frac{N-1}{|x|}\omega(|x|)=F'(H_N-|x|)=F'(Z)
		\qquad\text{in }B_{H_N}\setminus\{0\}.
		\]
		Since $w$ is Lipschitz, the divergence theorem applied to $wX$
		gives
		\[
		-\int_{B_{H_N}}F'(Z)w\dx=\int_{B_{H_N}}X\cdot\nabla w\dx
		=\int_{B_{H_N}}\omega(|x|)\partial_rw\dx.
		\]
		Inserting this into \eqref{eq:calibration-split} proves
		\eqref{eq:calibration-identity}.
		\par
		Finally, $\nabla Z(x)=-x/|x|$ for $x\in B_{H_N}\setminus\{0\}$, and
		$|\nabla v|\le1$ almost everywhere. Hence, almost everywhere in
		$B_{H_N}$,
		\[
		1\ge|\nabla Z+\nabla w|^2=1-2\partial_rw+|\nabla w|^2,
		\]
		which is the first inequality in
		\eqref{eq:active-gradient-constraint}. The second follows by
		multiplying by $\omega\ge0$ and integrating over $B_{H_N}$.
	\end{proof}
	\par
	\begin{proposition}[Quadratic stability at a fixed gradient scale]
		\label{prop:quadratic-normalized}
		There is a constant $c_N>0$ such that every globally Lipschitz
		function $v\colon\R^N\to\R$ with $\|v\|_2=1$,
		$\|\nabla v\|_\infty=1$, and $\E(v)>-\infty$ satisfies
		\begin{equation}\label{eq:quadratic-normalized}
			\delta(v)\ge c_N\inf\bigl\{\|v-\sigma Z(\cdot-y)\|_2^2:
			y\in\R^N,\ \sigma\in\{-1,1\}\bigr\}.
		\end{equation}
	\end{proposition}
	\par
	\begin{proof}
		We use $\mu$, $F$, $R_F$, and $\omega$ from
		\eqref{eq:calibration-F}--\eqref{eq:calibration-weight}, and we
		set
		\[
		d(v)=\inf\bigl\{\|v-\sigma Z(\cdot-y)\|_2:
		y\in\R^N,\ \sigma\in\{-1,1\}\bigr\},
		\]
		so that \eqref{eq:quadratic-normalized} reads
		$\delta(v)\ge c_Nd(v)^2$. The letter $C$ denotes positive constants
		depending only on $N$, which may change from line to line.
		We argue by contradiction and suppose that
		there are functions $v_j$ satisfying the assumptions of the
		proposition such that $d(v_j)>0$ and
		\begin{equation*}
			\frac{\delta(v_j)}{d(v_j)^2}\to0\qquad\text{as }j\to\infty.
		\end{equation*}
		Since $d(v_j)\le\|v_j\|_2+\|Z\|_2=2$, we have $\delta(v_j)\to0$.
		\par
		\medskip\noindent
		\emph{Step 1. Centering at a nearest cone.}
		Since $\|\nabla v_j\|_\infty=1$, \rev{every} normalization of $v_j$ by \eqref{eq:center-normalize} is a signed translate of \rev{$v_j$}. Hence \eqref{eq:L2-rate} gives
		\begin{equation*}
			d(v_j)\le K_N\delta(v_j)^{1/(2N+2)}\to0\qquad\text{as }j\to\infty.
		\end{equation*}
		For fixed $y\in\R^N$, set $g_j(y)=\int_{\R^N}v_j(x)Z(x-y)\dx$.
		Since $\|v_j\|_2=\|Z\|_2=1$, we have
		\begin{equation*}
			\|v_j-\sigma Z(\cdot-y)\|_2^2=2-2\sigma g_j(y)
			\qquad(y\in\R^N,\ \sigma\in\{-1,1\}),
		\end{equation*}
		and therefore $d(v_j)^2=2-2\sup_y|g_j(y)|$.
		The function $g_j$ is continuous, by the continuity of translations
		in $L^2(\R^N)$, and it tends to zero at infinity, because
		$Z(\cdot-y)$ vanishes outside $B_{H_N}(y)$ and hence
		\begin{equation*}
			|g_j(y)|\le\|v_j\|_{L^2(B_{H_N}(y))}\|Z\|_2\to0
			\qquad\text{as }|y|\to\infty.
		\end{equation*}
		As $d(v_j)\to0$, we have $\sup_y|g_j(y)|\to1$. In particular, for
		all sufficiently large $j$ this supremum is positive, and therefore
		it is attained at some $y_j\in\R^N$.
		Replacing $v_j$ by $v_j(\cdot+y_j)$ or by
		$-v_j(\cdot+y_j)$, according to the sign of $g_j(y_j)$, \rev{changes neither $\delta(v_j)$ nor $d(v_j)$}. Thus, we may
		assume that
		\begin{equation}\label{eq:nearest-cone}
			g_j(0)=\sup_{y\in\R^N}|g_j(y)|,
			\qquad\text{that is,}\qquad d(v_j)=\|v_j-Z\|_2.
		\end{equation}
		Set
		\[
		w_j=v_j-Z,\qquad
		\zeta_j=\frac{w_j}{\rev{d(v_j)}}.
		\]
		Then \rev{$\|w_j\|_2=d(v_j)\to0$}, $\|\zeta_j\|_2=1$, and
		$\delta(v_j)/\rev{d(v_j)^2}\to0$. Since
		$\|\nabla w_j\|_\infty\le2$, \eqref{eq:GN} gives
		$\|w_j\|_\infty\le2H_N\rev{d(v_j)^{2/(N+2)}}$, so that
		$\|w_j\|_\infty\to0$.
		\par
		We now derive two orthogonality relations.
		For $i=1,\ldots,N$ and $0<|t|\le1$,
		the difference quotients $t^{-1}\bigl(Z(x-te_i)-Z(x)\bigr)$ are
		bounded by $1$, vanish outside a fixed ball, and converge to
		$-\partial_iZ(x)$ as $t\to0$ for almost every $x\in\R^N$.
		As $v_j$ is bounded, the dominated convergence theorem shows that the
		partial derivatives of $g_j$ at $y=0$ exist and are obtained by
		differentiation under the integral sign. By \eqref{eq:nearest-cone},
		$g_j$ attains its maximum at $y=0$, so these derivatives vanish.
		Therefore,
		\begin{equation*}
			\begin{aligned}
				0=\partial_ig_j(0)
				=-\int_{\R^N}v_j\partial_iZ\dx=\int_{B_{H_N}}v_j\frac{x_i}{|x|}\dx
				\qquad(i=1,\ldots,N).
			\end{aligned}
		\end{equation*}
		Moreover, $\int_{B_{H_N}}Z(x)\,x_i/|x|\dx=0$, because $Z$
		is radial.
		Subtracting these identities and dividing by \rev{$d(v_j)$}, we obtain
		\begin{equation}\label{eq:translation-orthogonality}
			\int_{B_{H_N}}\zeta_j(x)\frac{x_i}{|x|}\dx=0
			\qquad(i=1,\ldots,N).
		\end{equation}
		Finally, expanding $\|Z+w_j\|_2^2=\|Z\|_2^2$ gives
		\begin{equation}\label{eq:quadratic-mass-orthogonality}
			2\int_{B_{H_N}}Z\zeta_j\dx=-\rev{d(v_j)}.
		\end{equation}
		\par
		\medskip\noindent
		\emph{Step 2. Weighted gradient bound.}
		By \eqref{eq:GN}, $|v_j|\le H_N$, and $0\le Z\le H_N$.
		Since $Z+\tau w_j=(1-\tau)Z+\tau v_j$, we have
		$|Z+\tau w_j|\le H_N$ for $\tau\in[0,1]$, and
		\eqref{eq:remainder-formula} gives
		\begin{equation}\label{eq:logarithmic-semiconcavity}
			R_F(Z,w_j)\le Kw_j^2\quad\text{in }B_{H_N},
			\qquad K=\log H_N^2+3-\mu>0.
		\end{equation}
		Here $K>0$ because $F'(H_N)=2H_N(\log H_N^2+1-\mu)>0$ by
		Lemma~\ref{lem:logarithmic-calibration}\textup{(i)}.
		Outside $B_{H_N}$ we have $v_j=w_j$. Since
		$\|w_j\|_\infty\to0$ by Step~1, we have $|v_j|\le e^{\mu/2}$ outside
		$B_{H_N}$ for all sufficiently large $j$, and hence
		\begin{equation*}
			F(v_j)=v_j^2(\log v_j^2-\mu)\le0
			\qquad\text{in }\R^N\setminus B_{H_N}.
		\end{equation*}
		Inserting \eqref{eq:logarithmic-semiconcavity} and $F(v_j)\le0$
		into \eqref{eq:calibration-identity}, and using
		\eqref{eq:active-gradient-constraint}, we get
		\begin{equation*}
			\frac12\int_{B_{H_N}}\omega|\nabla w_j|^2\dx
			\le\int_{B_{H_N}}\omega\,\partial_rw_j\dx
			\le\delta(v_j)+K\rev{d(v_j)^2}
			\qquad\text{for large }j.
		\end{equation*}
		Since $\delta(v_j)/\rev{d(v_j)^2}\to0$, dividing by
		\rev{$d(v_j)^2$} and by \rev{$d(v_j)$}, respectively,
		and using $\partial_rw_j\ge0$, we obtain
		\begin{equation}\label{eq:weighted-bounds}
			\int_{B_{H_N}}\omega|\nabla \zeta_j|^2\dx\le C,
			\qquad
			\partial_r\zeta_j\ge0\ \text{a.e. in }B_{H_N},
			\qquad
			\int_{B_{H_N}}\omega\,\partial_r\zeta_j\dx\to0\qquad\text{as }j\to\infty.
		\end{equation}
		\par
		\medskip\noindent
		\emph{Step 3. No concentration at the vertex.}
		Set $\ell=H_N/2$. By Lemma~\ref{lem:logarithmic-calibration}\textup{(i)},
		the function $\omega(r)/r$ is positive on $(0,\ell]$ and tends to
		$F'(H_N)/N>0$ as $r\to0^+$. Hence there is $c>0$, depending
		only on $N$, such that $\omega(r)\ge cr$ for $0<r\le\ell$.
		Using polar coordinates, $|\partial_r\zeta_j|\le|\nabla \zeta_j|$, and
		\eqref{eq:weighted-bounds}, we obtain
		\begin{equation}\label{eq:radial-weighted}
			\int_{\mathbb S^{N-1}}\int_0^\ell
			r^N|\partial_r\zeta_j(r\theta)|^2\,dr\,d\theta
			=\int_{B_\ell}|x||\partial_r\zeta_j|^2\dx
			\le\frac1c\int_{B_{H_N}}\omega|\nabla \zeta_j|^2\dx
			\le C.
		\end{equation}
		Since $\zeta_j$ is Lipschitz, its restriction to each radial segment is
		absolutely continuous. For almost every $\theta\in\mathbb S^{N-1}$
		and $0<t<\ell/2\le s\le\ell$, one has 
		\begin{equation*}
			\begin{aligned}
				\rev{|\zeta_j(t\theta)|^2}
				&=\rev{\left|\zeta_j(s\theta)-\int_t^s
					\partial_r\zeta_j(r\theta)\,dr\right|^2}\\
				&\le2|\zeta_j(s\theta)|^2
				+\rev{2\left(\int_t^s r^{-N/2}\,r^{N/2}
					|\partial_r\zeta_j(r\theta)|\,dr\right)^2}\\
				&\le2|\zeta_j(s\theta)|^2
				+\rev{2\left(\int_t^\ell r^{-N}\,dr\right)
					\int_0^\ell r^N|\partial_r\zeta_j(r\theta)|^2\,dr}.
			\end{aligned}
		\end{equation*}
		\rev{The left-hand side does not depend on $s$. We integrate this
			inequality with respect to $s$ over $[\ell/2,\ell]$, divide it by
			$\ell/2$, and then integrate it over $\theta\in\mathbb S^{N-1}$. We estimate the right-hand side by
			means of \eqref{eq:radial-weighted} and the bounds
			$s^{N-1}\ge(\ell/2)^{N-1}$ for $s\in[\ell/2,\ell]$ and
			$r^{-N}\le t^{1-N}r^{-1}$ for $r\ge t$. Since $\|\zeta_j\|_2=1$,
			we obtain, for $0<t<\ell/2$,
			\begin{equation*}
				\begin{aligned}
					\int_{\mathbb S^{N-1}}|\zeta_j(t\theta)|^2\,d\theta
					&\le\frac4\ell\int_{\ell/2}^\ell\int_{\mathbb S^{N-1}}
					|\zeta_j(s\theta)|^2\,d\theta\,ds\\
					&\quad+2\left(\int_t^\ell r^{-N}\,dr\right)
					\int_{\mathbb S^{N-1}}\int_0^\ell
					r^N|\partial_r\zeta_j(r\theta)|^2\,dr\,d\theta\\
					&\le\frac4\ell\Bigl(\frac2\ell\Bigr)^{N-1}
					\int_{\ell/2}^\ell\int_{\mathbb S^{N-1}}
					|\zeta_j(s\theta)|^2s^{N-1}\,d\theta\,ds
					+Ct^{1-N}\int_t^\ell\frac{dr}r\\
					&\le C+Ct^{1-N}\log\frac\ell t.
				\end{aligned}
			\end{equation*}
			Let $0<\eta<\ell/2$. Multiplying this inequality by $t^{N-1}$
			and integrating over $t\in(0,\eta)$, we get, by polar coordinates,
			\begin{equation*}
				\int_{B_\eta}\zeta_j^2\dx
				=\int_0^\eta t^{N-1}\int_{\mathbb S^{N-1}}
				|\zeta_j(t\theta)|^2\,d\theta\,dt
				\le C\int_0^\eta\Bigl(t^{N-1}+\log\frac\ell t\Bigr)\,dt
				=\frac{C\eta^N}N+C\eta\Bigl(1+\log\frac\ell\eta\Bigr).
		\end{equation*}}
		Since $\ell=H_N/2$ is fixed and $\eta^N\le C\eta$ for
		$0<\eta<\ell/2$, it follows that
		\begin{equation}\label{eq:vertex-tightness}
			\int_{B_\eta}\zeta_j^2\dx\le C\eta\bigl(1+\log(H_N/\eta)\bigr)
			\qquad(0<\eta<H_N/4).
		\end{equation}
		\par
		\medskip\noindent
		\emph{Step 4. No concentration at the boundary or outside the ball.}
		Let $0<\eta<H_N$ be so small that $L_\eta:=\mu-3-\log(4\eta^2)>0$, and
		let $j$ be so large that $\|w_j\|_\infty\le\eta$. In the collar
		$B_{H_N}\setminus B_{H_N-\eta}$ we have $0\le Z\le\eta$ and
		$|Z+\tau w_j|\le2\eta$ for $\tau\in[0,1]$, so that
		\eqref{eq:remainder-formula} gives $R_F(Z,w_j)\le-L_\eta w_j^2$.
		Outside $B_{H_N}$ we have $|v_j|\le\eta$, and hence
		$-F(v_j)=(\mu-\log v_j^2)v_j^2\ge L_\eta w_j^2$.
		In $B_{H_N-\eta}$ we use \eqref{eq:logarithmic-semiconcavity}.
		Inserting these three bounds into \eqref{eq:calibration-identity}
		and discarding the nonnegative term
		$\int_{B_{H_N}}\omega\,\partial_rw_j\dx$, we obtain
		\begin{equation*}
			\begin{aligned}
				\delta(v_j)
				&\ge-K\int_{B_{H_N-\eta}}w_j^2\dx
				+L_\eta\int_{\R^N\setminus B_{H_N-\eta}}w_j^2\dx\\
				&\ge-K\rev{d(v_j)^2}
				+L_\eta\int_{\R^N\setminus B_{H_N-\eta}}w_j^2\dx,
			\end{aligned}
		\end{equation*}
		where the last inequality holds because $K>0$ and
		$\|w_j\|_2=\rev{d(v_j)}$.
		Therefore, for every such $\eta$ and all large $j$,
		\begin{equation}\label{eq:boundary-tail-tightness}
			\int_{\R^N\setminus B_{H_N-\eta}}\zeta_j^2\dx
			\le\frac{K+\delta(v_j)/\rev{d(v_j)^2}}{L_\eta},
		\end{equation}
		and $L_\eta\to\infty$ as $\eta\to0^+$.
		\par
		\medskip\noindent
		\emph{Step 5. Compactness and the structure of the limit.}
		Since $\|\zeta_j\|_2=1$, we may first extract a subsequence converging
		weakly to some $\zeta$ in $L^2(\R^N)$. For $0<\eta<H_N/4$, set
		\[
		D_\eta=\{x\in\R^N:\eta<|x|<H_N-\eta\}
		\qquad\text{and}\qquad
		m_\eta=\min_{[\eta,H_N-\eta]}\omega>0.
		\]
		By \eqref{eq:weighted-bounds},
		\begin{equation*}
			\int_{D_\eta}|\nabla \zeta_j|^2\dx
			\le\frac1{m_\eta}\int_{B_{H_N}}\omega|\nabla \zeta_j|^2\dx
			\le\frac C{m_\eta}.
		\end{equation*}
		Together with $\|\zeta_j\|_2=1$, this shows that $(\zeta_j)$ is bounded in
		$W^{1,2}(D_\eta)$.
		Then we may assume that,
		for a further subsequence,
		\begin{equation*}
			\zeta_j\to \zeta\quad\text{strongly in }L^2(D_\eta),
			\qquad \zeta_j\to \zeta\quad\text{weakly in }W^{1,2}(D_\eta)
		\end{equation*}
		as $j\to\infty$, for every $0<\eta<H_N/4$.
		\par
		We next extend the strong convergence to the whole space.
		For sufficiently small $\eta$, \eqref{eq:vertex-tightness},
		\eqref{eq:boundary-tail-tightness}, and
		$\delta(v_j)/\rev{d(v_j)^2}\to0$ imply
		\begin{equation*}
			\limsup_{j\to\infty}\int_{\R^N\setminus D_\eta}\zeta_j^2\dx
			\le C\eta\left(1+\log\frac{H_N}{\eta}\right)+\frac K{L_\eta}
			\to0\qquad\text{as }\eta\to0^+.
		\end{equation*}
		Weak lower semicontinuity gives the same upper bound for
		$\int_{\R^N\setminus D_\eta}\zeta^2\dx$. Using the local strong convergence,
		we therefore obtain
		\begin{equation*}
			\begin{aligned}
				\limsup_{j\to\infty}\|\zeta_j-\zeta\|_2^2
				\le2\limsup_{j\to\infty}\int_{\R^N\setminus D_\eta}\zeta_j^2\dx
				+2\int_{\R^N\setminus D_\eta}\zeta^2\dx
				\to0\qquad\text{as }\eta\to0^+.
			\end{aligned}
		\end{equation*}
		Consequently, $\zeta_j\to \zeta$ in $L^2(\R^N)$ and $\|\zeta\|_2=1$. Moreover,
		by \eqref{eq:boundary-tail-tightness} and weak lower semicontinuity,
		$\int_{\R^N\setminus B_{H_N}}\zeta^2\dx\le K/L_\eta$ for every
		sufficiently small $\eta>0$, so that $\zeta=0$ almost everywhere outside
		$B_{H_N}$.
		\par
		To identify the radial dependence of $\zeta$, we use
		$\partial_r\zeta_j\ge0$ and \eqref{eq:weighted-bounds} to obtain
		\begin{equation*}
			\|\partial_r\zeta_j\|_{L^1(D_\eta)}
			\le\frac1{m_\eta}\int_{B_{H_N}}\omega\,\partial_r\zeta_j\dx
			\to0\qquad\text{as }j\to\infty.
		\end{equation*}
		Since $\partial_r\zeta_j\to\partial_r\zeta$ weakly in $L^2(D_\eta)$,
		it follows that $\partial_r\zeta=0$ almost everywhere in $D_\eta$ for every
		$\eta$, and hence in $B_{H_N}\setminus\{0\}$. The map
		$(r,\theta)\mapsto r\theta$ is a diffeomorphism of
		$(\eta,H_N-\eta)\times\mathbb S^{N-1}$ onto $D_\eta$. In these coordinates,
		$\zeta$ belongs to $W^{1,2}\bigl((\eta,H_N-\eta)\times\mathbb S^{N-1}\bigr)$ and $\partial_r\zeta=0$, so $\zeta$ does not
		depend on $r$. Thus, for some function $\varphi$ on $\mathbb S^{N-1}$,
		\begin{equation}\label{eq:critical-direction}
			\zeta(x)=\varphi\left(\frac{x}{|x|}\right)
			\qquad\text{for a.e. }x\in B_{H_N}.
		\end{equation}
		When $N\ge2$, the $W^{1,2}(D_\eta)$ regularity of $\zeta$ for any fixed $\eta$
		and this change of variables imply $\varphi\in W^{1,2}(\mathbb S^{N-1})$, and
		\begin{equation*}
			|\nabla \zeta(x)|=\frac1{|x|}
			\left|\nabla_{\mathbb S^{N-1}}\varphi\left(\frac{x}{|x|}\right)\right|
			\qquad\text{for a.e. }x\in B_{H_N}.
		\end{equation*}
		\par
		Finally, the strong convergence in $L^2(\R^N)$ allows us to pass to the
		limit in
		\eqref{eq:translation-orthogonality} and
		\eqref{eq:quadratic-mass-orthogonality}, since both $Z$ and
		$\mathbf1_{B_{H_N}}x_i/|x|$ belong to $L^2(\R^N)$.
		We get $\int_{B_{H_N}}\zeta\,x_i/|x|\dx=0$ and
		$\int_{B_{H_N}}Z\zeta\dx=0$. By \eqref{eq:critical-direction} and
		polar coordinates, these integrals are positive multiples of
		$\int_{\mathbb S^{N-1}}\varphi\,\theta_i\,d\theta$ and
		$\int_{\mathbb S^{N-1}}\varphi\,d\theta$, respectively.
		Hence
		\begin{equation}\label{eq:critical-spherical-orthogonality}
			\int_{\mathbb S^{N-1}}\varphi\,d\theta=0,
			\qquad
			\int_{\mathbb S^{N-1}}\varphi\,\theta_i\,d\theta=0
			\quad(i=1,\ldots,N).
		\end{equation}
		If $N=1$, these two conditions read
		$\varphi(1)+\varphi(-1)=0$ and $\varphi(1)-\varphi(-1)=0$.
		Hence both values vanish, so $\zeta=0$, contradicting $\|\zeta\|_2=1$.
		This proves the proposition for $N=1$.
		\par
		\medskip\noindent
		\emph{Step 6. The limiting inequality for $N\ge2$.}
		By \eqref{eq:calibration-identity}, \eqref{eq:active-gradient-constraint},
		and $F(v_j)\le0$ outside $B_{H_N}$, for large $j$,
		\begin{equation*}
			\frac{\delta(v_j)}{\rev{d(v_j)^2}}
			\ge\frac12\int_{B_{H_N}}\omega|\nabla \zeta_j|^2\dx
			-\int_{B_{H_N}}\frac{R_F(Z,w_j)}{\rev{d(v_j)^2}}\dx.
		\end{equation*}
		After passing to a further subsequence, $\zeta_j\to \zeta$ almost everywhere.
		Since $Z>0$ in $B_{H_N}$ and $w_j\to0$ uniformly as $j\to\infty$,
		\eqref{eq:remainder-formula} gives
		\begin{equation*}
			\frac{R_F(Z,w_j)}{\rev{d(v_j)^2}}
			\to\bigl(\log Z^2+3-\mu\bigr)\zeta^2
			\qquad\text{a.e. in }B_{H_N}.
		\end{equation*}
		Applying Fatou's lemma to the nonnegative functions
		$K\zeta_j^2-R_F(Z,w_j)/\rev{d(v_j)^2}$ and using the strong convergence in
		$L^2(\R^N)$, we get
		\begin{equation*}
			\limsup_{j\to\infty}\int_{B_{H_N}}
			\frac{R_F(Z,w_j)}{\rev{d(v_j)^2}}\dx
			\le\int_{B_{H_N}}\bigl(\log Z^2+3-\mu\bigr)\zeta^2\dx.
		\end{equation*}
		The right-hand side is finite by \eqref{eq:critical-direction}, because
		$\varphi\in L^2(\mathbb S^{N-1})$ and the logarithmic singularity at
		$|x|=H_N$ is integrable.
		Weak lower semicontinuity on the annuli $D_\eta$, followed by
		$\eta\to0^+$, and $\delta(v_j)/\rev{d(v_j)^2}\to0$ now yield
		\begin{equation}\label{eq:critical-quadratic-form}
			0\ge\frac12\int_{B_{H_N}}\omega|\nabla \zeta|^2\dx
			-\int_{B_{H_N}}\bigl(\log Z^2+3-\mu\bigr)\zeta^2\dx.
		\end{equation}
		\par
		\medskip\noindent
		\emph{Step 7. The spectral gap for $N\ge2$.}
		By Lemma~\ref{lem:logarithmic-calibration}\textup{(i)} and $N\ge2$, the
		radial coefficient
		\begin{equation*}
			\gamma:=\int_0^{H_N}\omega(r)r^{N-3}\,dr
		\end{equation*}
		is finite and positive. To compute the other radial coefficient,
		we use \eqref{eq:calibration-ode} and integrate by parts twice:
		\begin{equation*}
			\begin{aligned}
				\int_0^{H_N}F''(H_N-r)r^{N-1}\,dr
				&=(N-1)\int_0^{H_N}F'(H_N-r)r^{N-2}\,dr\\
				&=(N-1)\int_0^{H_N}\frac{(r^{N-1}\omega(r))'}r\,dr\\
				&=(N-1)\gamma.
			\end{aligned}
		\end{equation*}
		The boundary terms vanish by $F'(0)=\omega(H_N)=0$,
		$\omega(r)=O(r)$ as $r\to0^+$, and $N\ge2$. Since $F''(t)/2=\log t^2+3-\mu$, we obtain
		\begin{equation*}
			\int_0^{H_N}\bigl(\log(H_N-r)^2+3-\mu\bigr)r^{N-1}\,dr
			=\frac{N-1}{2}\gamma.
		\end{equation*}
		\par
		Using \eqref{eq:critical-direction} and polar coordinates,
		\eqref{eq:critical-quadratic-form} therefore becomes
		\begin{equation*}
			0\ge\frac\gamma2\left(
			\int_{\mathbb S^{N-1}}|\nabla_{\mathbb S^{N-1}}\varphi|^2\,d\theta
			-(N-1)\int_{\mathbb S^{N-1}}\varphi^2\,d\theta\right).
		\end{equation*}
		\par
		\rev{We recall some facts on spherical harmonics (see, e.g.,
			\cite[Sections~1.1, 1.4, and~1.8]{DaiXu2013}). A \emph{spherical
				harmonic} of degree $k\ge0$ is the restriction to $\mathbb S^{N-1}$
			of a harmonic polynomial on $\R^N$ which is homogeneous of degree
			$k$. Those of degree $0$ are the constants, and those of degree $1$
			are the linear combinations of $\theta_1,\ldots,\theta_N$. Spherical
			harmonics of different degrees are orthogonal in
			$L^2(\mathbb S^{N-1})$. Every function in
			$L^2(\mathbb S^{N-1})$ is the sum of a series $\sum_{k\ge0}Y_k$
			converging in $L^2(\mathbb S^{N-1})$, where $Y_k$ is a spherical
			harmonic of degree $k$. Moreover, every spherical harmonic $Y$ of
			degree $k$ is an eigenfunction of the Laplace--Beltrami operator on
			$\mathbb S^{N-1}$, namely}
		\begin{equation*}
			\rev{\int_{\mathbb S^{N-1}}\nabla_{\mathbb S^{N-1}}Y\cdot
				\nabla_{\mathbb S^{N-1}}\psi\,d\theta
				=k(k+N-2)\int_{\mathbb S^{N-1}}Y\psi\,d\theta
				\qquad\text{for every }\psi\in W^{1,2}(\mathbb S^{N-1}).}
		\end{equation*}
		\rev{Let $\sum_{k\ge0}Y_k$ be the expansion of $\varphi$.}
		The orthogonality conditions \eqref{eq:critical-spherical-orthogonality}
		\rev{mean that $\varphi$ is orthogonal in $L^2(\mathbb S^{N-1})$ to the}
		spherical harmonics of degrees $0$ and $1$.
		Hence \rev{$Y_0=Y_1=0$, so that}
		$\varphi=\sum_{k\ge2}Y_k$ \rev{and
			$\int_{\mathbb S^{N-1}}\varphi^2\,d\theta
			=\sum_{k\ge2}\int_{\mathbb S^{N-1}}Y_k^2\,d\theta$.
			Since $\varphi\in W^{1,2}(\mathbb S^{N-1})$, the identity above for $Y=Y_k$,
			with $\psi=\varphi$ and with $\psi=Y_l$, gives, for $k,l\ge2$,}
		\begin{equation*}
			\begin{aligned}
				\rev{\int_{\mathbb S^{N-1}}\nabla_{\mathbb S^{N-1}}Y_k\cdot
					\nabla_{\mathbb S^{N-1}}\varphi\,d\theta}
				&\rev{{}=k(k+N-2)\int_{\mathbb S^{N-1}}Y_k\varphi\,d\theta
					=k(k+N-2)\int_{\mathbb S^{N-1}}Y_k^2\,d\theta,}\\
				\rev{\int_{\mathbb S^{N-1}}\nabla_{\mathbb S^{N-1}}Y_k\cdot
					\nabla_{\mathbb S^{N-1}}Y_l\,d\theta}
				&\rev{{}=k(k+N-2)\int_{\mathbb S^{N-1}}Y_kY_l\,d\theta,}
			\end{aligned}
		\end{equation*}
		\rev{and the last integral vanishes for $k\ne l$. Expanding the square,
			we therefore get, for every $n\ge2$,}
		\begin{equation*}
			\rev{0\le\int_{\mathbb S^{N-1}}\Bigl|\nabla_{\mathbb S^{N-1}}
				\Bigl(\varphi-\sum_{k=2}^nY_k\Bigr)\Bigr|^2\,d\theta
				=\int_{\mathbb S^{N-1}}|\nabla_{\mathbb S^{N-1}}\varphi|^2\,d\theta
				-\sum_{k=2}^nk(k+N-2)\int_{\mathbb S^{N-1}}Y_k^2\,d\theta.}
		\end{equation*}
		Since $k(k+N-2)\ge2N$
		for $k\ge2$, \rev{letting $n\to\infty$,} we obtain
		\begin{equation*}
			\int_{\mathbb S^{N-1}}|\nabla_{\mathbb S^{N-1}}\varphi|^2\,d\theta
			\rev{{}\ge\sum_{k\ge2}k(k+N-2)\int_{\mathbb S^{N-1}}Y_k^2\,d\theta}
			\ge2N\int_{\mathbb S^{N-1}}\varphi^2\,d\theta.
		\end{equation*}
		\rev{Combining this with the inequality obtained from
			\eqref{eq:critical-quadratic-form}} yields
		\begin{equation*}
			0\ge\frac{\gamma(N+1)}2\int_{\mathbb S^{N-1}}\varphi^2\,d\theta.
		\end{equation*}
		As $\gamma>0$, this forces $\varphi=0$, hence $\zeta=0$, contradicting
		$\|\zeta\|_2=1$.
		This completes the proof.
	\end{proof}
	\par
	\begin{proof}[Proof of Theorem~\ref{thm:stability}]
		Let $\lambda=\|\nabla u\|_\infty^{2/(N+2)}$ and
		$v=\lambda^{-N/2}u(\cdot/\lambda)$.
		By \eqref{eq:scaling} with $t=1/\lambda$ and \eqref{eq:deficit}, we have
		$\|v\|_2=\|\nabla v\|_\infty=1$, $\E(v)>-\infty$, and
		$\delta(v)=\delta(u)$. The map
		$f\mapsto\lambda^{N/2}f(\lambda\,\cdot)$ is an isometry of
		$L^2(\R^N)$ which maps $v$ to $u$ and $\mathcal M$ onto itself.
		Since the signed translates of $Z$ belong to $\mathcal M$,
		Proposition~\ref{prop:quadratic-normalized} therefore gives
		\[
		\delta(u)=\delta(v)\ge c_N\inf_{w\in\mathcal M}\|v-w\|_2^2
		=c_N\inf_{w\in\mathcal M}\|u-w\|_2^2.
		\]
		\par
		It remains to prove that the exponent $2$ cannot be replaced by
		any smaller positive exponent. For $0<\varepsilon<1/2$, set
		\begin{equation}\label{eq:two-cone-function}
			u_\varepsilon(x)
			=\bigl(H_N(1-\varepsilon)^{1/(N+2)}-|x|\bigr)_+
			+\bigl(H_N\varepsilon^{1/(N+2)}-|x-4H_Ne_1|\bigr)_+.
		\end{equation}
		The two cones have disjoint supports, and their masses are
		$1-\varepsilon$ and $\varepsilon$ by \eqref{eq:cone-mass}.
		Hence $u_\varepsilon$ is the maximum of the two cones, so it is
		globally $1$-Lipschitz, and
		$\|u_\varepsilon\|_2=\|\nabla u_\varepsilon\|_\infty=1$.
		Applying \eqref{eq:cone-log} to each cone, we get
		\begin{equation}\label{eq:two-cone-deficit}
			\begin{aligned}
				\delta(u_\varepsilon)
				&=-\frac2{N+2}\bigl((1-\varepsilon)\log(1-\varepsilon)
				+\varepsilon\log\varepsilon\bigr)=\frac2{N+2}\varepsilon|\log\varepsilon|+O(\varepsilon)\qquad\text{as }\varepsilon\to0^+.
			\end{aligned}
		\end{equation}
		Let $D_\varepsilon=\inf_{w\in\mathcal M}\|u_\varepsilon-w\|_2$ and
		choose $W_\varepsilon\in\mathcal M$ such that
		\begin{equation*}
			\|u_\varepsilon-W_\varepsilon\|_2^2
			\le D_\varepsilon^2+\varepsilon^2.
		\end{equation*}
		As $\varepsilon\to0^+$, the first cone converges to $Z$ uniformly
		and the second one has mass $\varepsilon$, so that $u_\varepsilon\to Z$
		in $L^2(\R^N)$. Since $Z\in\mathcal M$, we have
		$D_\varepsilon\le\|u_\varepsilon-Z\|_2\to0$, and the choice of
		$W_\varepsilon$ and the triangle inequality give
		\begin{equation*}
			\|W_\varepsilon-Z\|_2
			\le\|W_\varepsilon-u_\varepsilon\|_2
			+\|u_\varepsilon-Z\|_2
			\le\sqrt{D_\varepsilon^2+\varepsilon^2}
			+\|u_\varepsilon-Z\|_2\to0\qquad\text{as }\varepsilon\to0^+.
		\end{equation*}
		Write
		$W_\varepsilon=\sigma_\varepsilon\lambda_\varepsilon^{N/2}Z(\lambda_\varepsilon(\cdot-y_\varepsilon))$
		with $\sigma_\varepsilon\in\{-1,1\}$, $\lambda_\varepsilon>0$, and $y_\varepsilon\in\R^N$. We claim that
		\begin{equation}\label{eq:cone-parameter-compactness}
			\sigma_\varepsilon=1\ \text{for all sufficiently small }\varepsilon,\qquad
			\lambda_\varepsilon\to1,\qquad y_\varepsilon\to0\qquad\text{as }\varepsilon\to0^+.
		\end{equation}
		Indeed, since $\|Z\|_2=\|W_\varepsilon\|_2=1$,
		\begin{equation*}
			\int_{\R^N}Z(x)W_\varepsilon(x)\dx
			=1-\frac12\|W_\varepsilon-Z\|_2^2\to1\qquad\text{as }\varepsilon\to0^+.
		\end{equation*}
		If $\sigma_\varepsilon=-1$, then $W_\varepsilon\le0$ and this integral is nonpositive.
		Hence $\sigma_\varepsilon=1$ for all sufficiently small $\varepsilon$.
		Next, $\|W_\varepsilon\|_\infty=\lambda_\varepsilon^{N/2}\|Z\|_\infty$ and
		$\|W_\varepsilon\|_1=\lambda_\varepsilon^{-N/2}\|Z\|_1$, so that
		\begin{equation*}
			\int_{\R^N}Z(x)W_\varepsilon(x)\dx\le\|Z\|_1\|Z\|_\infty
			\min\{\lambda_\varepsilon^{N/2},\lambda_\varepsilon^{-N/2}\}.
		\end{equation*}
		Therefore, $\lambda_\varepsilon$ is bounded and bounded away from zero
		for all sufficiently small $\varepsilon$. Since $W_\varepsilon$ vanishes outside
		$B_{H_N/\lambda_\varepsilon}(y_\varepsilon)$ and
		$Z$ vanishes outside $B_{H_N}$, the integral above is zero whenever
		$|y_\varepsilon|\ge H_N+H_N/\lambda_\varepsilon$. Hence $y_\varepsilon$ is bounded
		as well. Let $\varepsilon_j\to0^+$ be a sequence such that
		$(\lambda_{\varepsilon_j},y_{\varepsilon_j})\to(\lambda_0,y_0)$ as $j\to\infty$, for some
		$(\lambda_0,y_0)\in(0,\infty)\times\R^N$. By the continuity of dilations and
		translations in $L^2(\R^N)$, the functions $W_{\varepsilon_j}$ converge to
		$\lambda_0^{N/2}Z(\lambda_0(\cdot-y_0))$ in $L^2(\R^N)$, and
		therefore $Z=\lambda_0^{N/2}Z(\lambda_0(\cdot-y_0))$. These two continuous
		functions are positive exactly in $B_{H_N}$ and in
		$B_{H_N/\lambda_0}(y_0)$, respectively, so that $\lambda_0=1$ and $y_0=0$.
		As the limit does not depend on the sequence $(\varepsilon_j)$, we obtain
		\eqref{eq:cone-parameter-compactness}.
		\par
		In particular, $W_\varepsilon$
		vanishes outside $B_{2H_N}$ for all sufficiently small $\varepsilon$,
		whereas the smaller cone vanishes in $B_{3H_N}$ and has mass
		$\varepsilon$. Hence
		\begin{equation*}
			D_\varepsilon^2+\varepsilon^2
			\ge\|u_\varepsilon-W_\varepsilon\|_2^2
			\ge\varepsilon,
			\qquad D_\varepsilon^2\ge\frac\varepsilon2.
		\end{equation*}
		Combining this with \eqref{eq:two-cone-deficit}, we obtain, for
		$0<\alpha<2$,
		\begin{equation*}
			0\le\frac{\delta(u_\varepsilon)}{D_\varepsilon^\alpha}
			\le C\varepsilon^{1-\alpha/2}|\log\varepsilon|
			\to0\qquad\text{as }\varepsilon\to0^+,
		\end{equation*}
		where $C>0$ depends only on $N$. Hence, for every $0<\alpha<2$ and $c>0$,
		the nonnegative, compactly supported function $u_\varepsilon$ satisfies
		\[
		\delta(u_\varepsilon)<c\inf_{w\in\mathcal M}\|u_\varepsilon-w\|_2^\alpha
		\]
		if $\varepsilon$ is sufficiently small. This completes the proof.
	\end{proof}
	\par
	\begin{remark}[A prescribed Lipschitz bound]\label{rem:prescribed-slope}
		Let \rev{$S>0$} and let $\rho$ be a probability density on $\R^N$ with
		${u=\sqrt{\rho}}$ globally \rev{$S$}-Lipschitz. By Theorem~\ref{thm:logarithmic},
		the maximum of $\E(u)$ in this class is \rev{${m_S=C_N+\frac{2N}{N+2}\log S}$},
		attained exactly when $u$ is a translate of \rev{$Z_S(x)=S^{N/(N+2)}Z(S^{2/(N+2)}x)$}.
		For finite entropy we have
		\[
		\rev{\inf_{y\in\R^N}\|u-Z_S(\cdot-y)\|_2}
		\le (1+c_N^{-1})^{1/2}\rev{\bigl(m_S-\E(u)\bigr)^{1/2}},
		\]
		where $c_N$ is the constant in Proposition~\ref{prop:quadratic-normalized}.
		Indeed, let $L=\|\nabla u\|_\infty$ and \rev{$t=m_S-m_L$}.
		By scaling, the proposition bounds the distance to the translates of $Z_L$
		by $c_N^{-1/2}\sqrt{\delta(u)}$. Since \rev{$L\le S$} and $Z$ is radially nonincreasing,
		\rev{$Z_L\ge e^{-t/2}Z_S$}. Both cones have unit $L^2$ norm, so
		\rev{$\|Z_L-Z_S\|_2^2\le2(1-e^{-t/2})\le t$}. The estimate follows by the triangle
		and Cauchy--Schwarz inequalities, since \rev{$\delta(u)+t=m_S-\E(u)$}.
		For the two-cone functions in \eqref{eq:two-cone-function}, the Lipschitz constant is one
		and the distance to the translates of $Z$ is at least the distance to $\mathcal M$.
		Thus the exponent $1/2$ is optimal for \rev{$S=1$}, and the mass-preserving dilation
		gives the same conclusion for every \rev{$S>0$}.
	\end{remark}

	\begingroup
	\par
	\medskip
	\noindent\textbf{Acknowledgements.}
	This work was completed during the first author's visit to the Institute of Mathematics of the Polish Academy of Sciences, and he thanks the institute for its excellent academic environment and warm hospitality. B.~Li was supported by the China Scholarship Council (Grant No. 202606170036). J.~Mederski was partly supported by the National Science Centre, Poland, under the research grant 2025/57/B/ST1/04804.
	\par\medskip
	\noindent\textbf{Data availability.} The manuscript has no associated data.
	\par\smallskip
	\noindent\textbf{Conflict of interest.} The authors declare no conflict of interest.

	\par\endgroup
	\begingroup
	\sloppy
	\raggedright
	\raggedbottom
	
	\endgroup

\begin{thebibliography}{99}
		\setlength{\baselineskip}{10pt}
		
		\bibitem{BianchiEgnell1991}
		G.~Bianchi and H.~Egnell,
		A note on the Sobolev inequality,
		\emph{J. Funct. Anal.} \textbf{100} (1991), 18--24.
		
		\bibitem{BianchiEtAl2024}
		G.~Bianchi, R.~J.~Gardner, P.~Gronchi, and M.~Kiderlen,
		The P\'olya--Szeg\H{o} inequality for smoothing rearrangements,
		\emph{J. Funct. Anal.} \textbf{287} (2024), Paper No.~110422.
		
		\bibitem{BolleyEtAl2020}
		F.~Bolley, D.~Cordero-Erausquin, Y.~Fujita, I.~Gentil, and A.~Guillin,
		New sharp Gagliardo--Nirenberg--Sobolev inequalities and an improved
		Borell--Brascamp--Lieb inequality,
		\emph{Int. Math. Res. Not. IMRN} \textbf{2020}, no.~10, 3042--3083.
		
		\bibitem{BrezisLieb1985}
		H.~Brezis and E.~H.~Lieb,
		Sobolev inequalities with remainder terms,
		\emph{J. Funct. Anal.} \textbf{62} (1985), 73--86.
		
		\bibitem{Carlen1991}
		E.~A.~Carlen,
		Superadditivity of Fisher's information and logarithmic Sobolev inequalities,
		\emph{J. Funct. Anal.} \textbf{101} (1991), 194--211.
		
		
		\bibitem{DaiXu2013}
		\rev{F.~Dai and Y.~Xu,
			\emph{Approximation Theory and Harmonic Analysis on Spheres and Balls},
			Springer Monogr. Math., Springer, New York, 2013.}
		
		\bibitem{DelPinoDolbeault2003}
		M.~del Pino and J.~Dolbeault,
		The optimal Euclidean $L^p$-Sobolev logarithmic inequality,
		\emph{J. Funct. Anal.} \textbf{197} (2003), 151--161.
		
		\bibitem{DEFFL2025}
		J.~Dolbeault, M.~J.~Esteban, A.~Figalli, R.~L.~Frank, and M.~Loss,
		Sharp stability for Sobolev and log-Sobolev inequalities, with optimal
		dimensional dependence,
		\emph{Camb. J. Math.} \textbf{13} (2025), 359--430.
		
		\bibitem{EldanLehecShenfeld2020}
		R.~Eldan, J.~Lehec, and Y.~Shenfeld,
		Stability of the logarithmic Sobolev inequality via the F\"ollmer process,
		\emph{Ann. Inst. Henri Poincar\'e Probab. Stat.} \textbf{56} (2020), 2253--2269.
		
		\bibitem{FathiIndreiLedoux2016}
		M.~Fathi, E.~Indrei, and M.~Ledoux,
		Quantitative logarithmic Sobolev inequalities and stability estimates,
		\emph{Discrete Contin. Dyn. Syst.} \textbf{36} (2016), 6835--6853.
		
		\bibitem{Fujita2011}
		Y.~Fujita,
		An optimal logarithmic Sobolev inequality with Lipschitz constants,
		\emph{J. Funct. Anal.} \textbf{261} (2011), 1133--1144.
		
		\bibitem{G}
		R.~J.~Gardner, The Brunn--Minkowski inequality,
		\emph{Bull. Amer. Math. Soc.} (N.S.) \textbf{39} (2002), 355--405.
		
		\bibitem{Gross1975}
		L.~Gross,
		Logarithmic Sobolev inequalities,
		\emph{Amer. J. Math.} \textbf{97} (1975), 1061--1083.
		
		\bibitem{LiuWang2024}
		\rev{J.-G.~Liu and J.~Wang,
			The best constant for $L^\infty$-type Gagliardo--Nirenberg inequalities,
			\emph{Quart. Appl. Math.} \textbf{82} (2024), 305--338.}
		
		\bibitem{LutwakYangZhang2004}
		E.~Lutwak, D.~Yang, and G.~Zhang,
		Moment-entropy inequalities,
		\emph{Ann. Probab.} \textbf{32} (2004), no.~1B, 757--774.
		
		\bibitem{Nirenberg1959}
		L.~Nirenberg,
		On elliptic partial differential equations,
		\emph{Ann. Scuola Norm. Sup. Pisa Cl. Sci.} (3) \textbf{13} (1959), 115--162.
		
		\bibitem{Stam1959}
		A.~J.~Stam,
		Some inequalities satisfied by the quantities of information of Fisher and Shannon,
		\emph{Information and Control} \textbf{2} (1959), 101--112.
		
		\bibitem{Talenti1994}
		G.~Talenti,
		Inequalities in rearrangement invariant function spaces,
		in: \emph{Nonlinear Analysis, Function Spaces and Applications}, vol.~5,
		M.~Krbec, A.~Kufner, B.~Opic, and J.~R\'akosn\'ik (eds.),
		Prometheus, Praha, 1994, pp.~177--230.
		
		\bibitem{Weissler1978}
		F.~B.~Weissler,
		Logarithmic Sobolev inequalities for the heat-diffusion semigroup,
		\emph{Trans. Amer. Math. Soc.} \textbf{237} (1978), 255--269.
		
	\end{thebibliography}
\end{document}